\documentclass[11pt,a4paper,reqno]{amsart}
\usepackage[T1]{fontenc}
\usepackage{lmodern}
\usepackage[width=152mm,height=236mm,headheight=14pt,headsep=15pt,footskip=24pt]{geometry}
\usepackage{mathtools,amssymb,microtype,enumitem,tikz}
\usepackage{booktabs,tabularx}
\usepackage{hyperref}
\definecolor{ink}{RGB}{21,55,80}
\definecolor{ruleblue}{RGB}{36,90,119}
\hypersetup{colorlinks=true,linkcolor=ink,citecolor=ink,urlcolor=ink,
pdftitle={Spanning Trees with Few Leaves in 2-Connected Cubic Graphs},
pdfsubject={Combinatorics and graph theory},pdfauthor={}}
\setlist{leftmargin=2em,itemsep=2pt,topsep=4pt,parsep=0pt}
\setlist[enumerate]{label=\textup{(\roman*)}}
\newtheorem{theorem}{Theorem}[section]
\newtheorem{lemma}[theorem]{Lemma}
\newtheorem{prop}[theorem]{Proposition}
\newtheorem{cor}[theorem]{Corollary}
\newtheorem{checklem}[theorem]{Computational Lemma}
\theoremstyle{definition}
\newtheorem{defn}[theorem]{Definition}
\numberwithin{equation}{section}
\DeclareMathOperator{\ml}{ml}

\newcommand{\DD}{\mathsf D}
\newcommand{\RR}{\mathcal R}
\newcommand{\EE}{\mathcal C}
\newcommand{\ps}{\Psi_0}
\newcommand{\step}[1]{\par\smallskip\noindent\textit{#1.}\enspace\ignorespaces}
\allowdisplaybreaks[1]
\title[Spanning trees with few leaves in cubic graphs]{Spanning Trees with Few Leaves in\\ 2-Connected Cubic Graphs}
\author{Mingyuan Ma}
\email{623mmy@sina.com}

\author{Haoqian Pan}
\address{School of Mathematical Sciences, Key Laboratory of MEA(Ministry of Education) \& Shanghai Key Laboratory of PMMP, and Nantong Institute for Applied Mathematics and Artificial Intelligence, East China Normal University, Shanghai 200241, China}
\address{China Communications Information \& Technology Group Co., Ltd., Beijing 101399, China}
\email{52215500040@stu.ecnu.edu.cn}
\date{}
\begin{document}
\begin{abstract}
Every simple 2-connected cubic graph on $n$ vertices has a spanning
tree with at most $\max\{2,\lceil n/10\rceil\}$ leaves. We give a
computer-assisted proof of this bound, which settles the conjecture
of Goedgebeur, Ozeki, Van Cleemput and Wiener for $n>10$. Equality
holds at every order $10k$ with $k\ge2$. We first bound the cost of joining
a spanning tree or a separating forest to the rest of a graph at two
specified vertices. In a minimal counterexample, a partial matching
meets the short cycles and controls the number of uncovered vertices.
We use the Gallai--Edmonds decomposition to group the remaining cycles
and join the groups into a tree. Finite enumerations verify local
replacements and the existence of certain spanning paths.
\end{abstract}
\maketitle

\section{Introduction and main result}\label{sec:intro}

For a finite connected graph $G$, let
\[
 \ml(G)=\min\{\ell(T)\mid T\text{ is a spanning tree of }G\},
\]
where $\ell(T)$ is the number of vertices of degree one in $T$.
A graph of order at least two is traceable, that is, it has a Hamilton
path, precisely when $\ml(G)=2$. If $G$ is cubic, the degree sum in a
spanning tree gives
\[
 \ell(T)=2+|\{v\in V(G)\mid \deg_T(v)=3\}|.
\]
Thus the same problem can be phrased in terms of the number of branch
vertices of a spanning tree.

Goedgebeur, Ozeki, Van Cleemput and Wiener~\cite{govw} obtained a linear
bound with coefficient $13/85$ for 2-connected cubic graphs. They conjectured the bound
$\lceil n/10\rceil$ (see \cite[Conjecture~3.1 in the arXiv version]{govw}).
The two-leaf lower bound needs to be taken into account for small orders.
For instance, $\ml(K_4)=2$ whereas $\lceil4/10\rceil=1$.

\begin{theorem}\label{thm:main}
Every simple 2-connected cubic graph $G$ of order $n$ satisfies
\begin{equation}\label{eq:main}
             \ml(G)\le \max\{2,\lceil n/10\rceil\}.
\end{equation}
In particular, $\ml(G)\le\lceil n/10\rceil$ whenever $n>10$.
\end{theorem}

Thus every such graph of order at most twenty has a Hamilton path.
Corollary~\ref{cor:sharp} gives equality in \eqref{eq:main} at every
order $10k$ with $k\ge2$.

\subsection{Proof strategy}

Deleting an edge of a cubic graph leaves two vertices of degree two.
A spanning tree can use the deleted edge, in which case its restriction
is a forest separating the two ends. If it avoids the edge, the
restriction is a tree. A second issue arises when we replace a larger
part of the graph. A leaf at a point of attachment ceases to be a leaf
as soon as the tree uses the attachment. Thus an estimate for the
ordinary minimum leaf number of the part alone loses information.

We count a selected attachment as an extra half-edge at its endpoint
and say that it \emph{protects} that endpoint. In Section~\ref{sec:state}
we write $C$ for the minimum leaf count of a spanning tree with both
ends protected. For $m$ we take the minimum over three alternatives.
We may protect just the first end or just the second in a spanning
tree, or protect both in a spanning forest separating the ends.
Then $m-C$ is zero or one. Our local bound is
\[
                    6C+4m=10C+4(m-C)\le n.
\]
The term $10C$ charges ten vertices per leaf. The extra
four vertices are exactly the order of a diamond, which has $C=0$
and $m=1$. This allows us to replace a separated piece by an edge
or a diamond according to the value of $m-C$.

\step{Reduction to a matching problem}
In a smallest counterexample to the local estimate, suppressing the
diamonds away from the distinguished edge gives a cubic graph $H$.
Each suppressed diamond leaves one marked edge. Sections~\ref{sec:core}
and~\ref{sec:cut} rule out cycles of length at most four and
nontrivial cuts of size at most three in $H$.
Section~\ref{sec:short} separates the marks and classifies intersections
of the remaining short cycles. This permits us to prescribe disjoint
cycles to a matching theorem in Section~\ref{sec:matching}.

A perfect matching would leave a disjoint union of cycles. We allow
some vertices to remain uncovered in order to control how many marked
edges the matching uses. A used mark can cost a leaf on restoring its
diamond. An uncovered vertex gives a vertex of degree three in the
complement. The key bound is $3(x+p)\le d$, where $d$ is the number
of marks, $x$ the number used and $2p$ the number of uncovered vertices.
Indeed, the auxiliary graph obtained by subdividing the unused marks
has order $s=n-3d-x$. After allowing one leaf for each used mark,
\[
                    n-10x-s=3d-9x\ge9p.
\]
This gives the construction in Section~\ref{sec:branch} a budget of
nine tenths of a leaf per pair of uncovered vertices.

\step{From the matching to a tree}
Section~\ref{sec:branch} treats the components of the complement with
vertices of degree three. The remaining cycles can be as short as
seven, whereas the target allows one leaf per ten vertices. A spanning
path on three such cycles has two leaves and uses at least twenty-one
vertices. Section~\ref{sec:ge} uses the Gallai--Edmonds decomposition
to decide which cycles can be paired and where a third cycle can be
attached. The unresolved pairs need a path with a specified end.
Section~\ref{sec:assemble} chooses these ends simultaneously, joins the
components and expands the diamonds.

\step{The last unit of rounding}
The local estimate alone leaves open the equality $n=10(L-1)$ for a
counterexample with minimum leaf number $L$. Section~\ref{sec:global}
starts a second minimal-counterexample argument. Equality at every
edge permits the short-cycle reductions to be repeated without a
distinguished edge. This time the matching is perfect, and the same
assembly yields $10L\le n$.

\subsection{Notation and verification conventions}
\label{sec:notation}
We write $|H|$ for the order of a graph $H$.
Graphs are simple unless we explicitly allow parallel edges in a closure
or a contraction. The two vertex sets separated by an edge cut are
called its shores. For cubic graphs, 2-connectivity is equivalent to
connectivity without bridges. An edge cut is \emph{cyclic} if both shores
contain a cycle. A graph is cyclically 4-edge-connected if every cyclic
cut has size at least four. A matching is induced if its endpoints induce
exactly the edges of the matching.
\begin{center}
\small
\begin{tabularx}{\linewidth}{@{}lX@{}}
\toprule
Symbol & Meaning \\ \midrule
$R,G,e$ & Two-terminal block, its closure and the added root edge.\\
$A,B,C,S$ & Tree costs protecting the first, second or both terminals,
and the two-component cost protecting both.\\
$m,\gamma,\ps$ & $\min\{A,B,S\}$, $m-C$ and $6C+4m$, respectively.\\
$\DD,H,D$ & A diamond, the cubic core and the set of marked core edges.
A bare core edge carries no inserted diamond.\\
$X,N_X,N$ & Replacement graph in Section~\ref{sec:matching}, its
partial matching and the matching lifted to $H$.\\
$h,d,x,2p$ & $|H|$, $|D|$, $|D\cap N|$ and the number of vertices
of $H$ missed by $N$.\\
$J,F,K$ & Subdivided core, $J-N$ and its short root cycle, if present.\\
$D_*,A_*,C_*$ & The three vertex sets in the Gallai--Edmonds
decomposition of the graph on ordinary cycles.\\
$t,\lambda,W_U$ & Actual cycle length, effective length and budget of
a branch component. One unit is one tenth of a leaf.\\
\bottomrule
\end{tabularx}
\end{center}
A \emph{port} is an incidence at the boundary of a fragment. An
\emph{arm} is the connection at that incidence, possibly extended by
a diamond. We count distinct incidences separately even when they have
the same endpoint. A \emph{reconnection} joins exterior ends after
removing a fragment. An \emph{extension} first enlarges the fragment.
A \emph{restoration} constructs the required tree or forest in the
original graph from one in the reduced graph.

The six results headed \emph{Computational Lemma} use finite checks.
Table~\ref{tab:checks} in Appendix~\ref{app:core} lists their domains
and outputs. The accompanying computational supplement contains the
inputs, verification programs, execution record and checksums. The proofs explain why these finite
domains suffice. A successful construction for a given boundary state
requires only one witness, whereas a claim covering all states requires
a complete enumeration of the input states.

\section{Terminal states and the local inequality}\label{sec:state}

\begin{defn}
A \emph{two-terminal block} $R$ is a simple connected graph with two
distinct vertices $u,v$ of degree two, all other vertices of degree three,
such that $G=R+uv$ is bridgeless. We call $G$ the \emph{closure} and the
added edge $e=uv$ the \emph{root}. The root may be parallel to an edge
of $R$. To \emph{protect} a terminal is to count one extra half-edge
there. The cost of a forest is the number of vertices of the block that
have degree one after the specified half-edges have been counted.
\end{defn}

Let $A,B,C$ be the minimum costs of a spanning tree of $R$ with
only $u$ protected, only $v$ protected, or both protected, respectively. Let $S$ be the
minimum cost of a spanning forest with two components separating $u$ and
$v$, both protected. An isolated terminal with one half-edge still costs
one leaf. Set
\[
 m=\min\{A,B,S\},\qquad \gamma=m-C,\qquad
 \ps(R)=6C+4m=10C+4\gamma .
\]

\begin{theorem}[Local inequality]\label{thm:local}
Every two-terminal block $R$ satisfies $\ps(R)\le |R|$.
\end{theorem}

\begin{lemma}\label{lem:states}
For every two-terminal block with closure $G$,
\[
 C\le m\le C+1,\quad C\le A,B\le C+1,\quad S\le C+2,\quad m\le\ml(G).
\]
If $\ml(G)=L\ge3$, then $C\ge L-1$.
\end{lemma}
\begin{proof}
Adding protection or joining the two components of a separating forest
does not increase the cost. Removing one protection costs at most one
leaf. Cutting an edge of the terminal path in a tree attaining $C$
creates at most two leaves. Starting with a tree attaining $A$ and
adding protection at $v$ before the cut gives the sharper bound
$S\le A+1$ if $v$ is a leaf. If $v$ is not a leaf, cut the first edge
of the path at $v$. Its protected degree stays at least two, so again
$S\le A+1$. Interchanging the ends gives $S\le B+1$.

An optimal tree of $G$ containing the root becomes a separating forest
when the root is removed. The two protections replace the lost
incidences exactly. A tree avoiding the root already spans $R$ and
protecting either end cannot increase its leaf count. Thus $m\le L$
where $L=\ml(G)$.

Suppose now that $L\ge3$ and take a tree attaining $C$. If at most
one terminal is a leaf before protection, this very tree spans $G$
with at most $C+1$ leaves. If both are leaves, add the root. Both
leaves disappear, leaving exactly $C$ leaves on a connected unicyclic
graph. Its cycle cannot span $G$, since then $L=2$. At a vertex
where a tree branches off the cycle, delete an incident cycle edge.
That vertex retains degree two and only the other endpoint can become
a new leaf. This gives $L\le C+1$ in the second case as well.
\end{proof}

Write $\DD=K_4-uv$ for the \emph{diamond}, with terminals $u,v$ at the
ends of its missing edge. Its costs are $(A,B,C,S)=(1,1,0,2)$. A
Hamilton path between the terminals and a cut of this path give the
upper bounds. Each component with just one selected half-edge contributes
at least one leaf. To insert a diamond on an edge $ab$, delete $ab$ and
join $a,b$ to the two terminals of a fresh copy of $\DD$.

\step{Why the coefficients are six and four}
Lemma~\ref{lem:states} gives $\gamma\in\{0,1\}$. A bound of the form
$10C+\alpha\gamma$ charges ten vertices for a leaf in either state.
The diamond has $C=0$ and $\gamma=1$, so $\alpha\le4$. Conversely,
when a piece with $\gamma=1$ is replaced by a diamond, four vertices
remain in the smaller graph. To recover $10C$ vertices of savings
from the local bound alone we need $\alpha\ge4$. Taking $\alpha=4$
gives $10C+4(m-C)=6C+4m$. This also explains why the two cases in
the proof of Lemma~\ref{lem:core} use different replacements.

\begin{lemma}[Series and parallel composition]\label{lem:series}
Let $X,Y$ be two-terminal blocks with ordered terminals. Obtain $P$ by
joining the right terminal of $X$ to the left terminal of $Y$ by an edge.
Obtain $Q(X,Y)$ by adding two vertices, one adjacent to both left
terminals and the other to both right terminals. Then
\begin{align}
 C(P)&=C_X+C_Y,&\ps(P)&\le\ps(X)+\ps(Y),\label{eq:series}\\
 C(Q(X,Y))&=\min\{C_X+m_Y,C_Y+m_X\},&
 C(Q(X,\DD))&=m_X.\label{eq:parallel}
\end{align}
\end{lemma}
\begin{proof}
Every spanning tree of $P$ uses the joining edge. Distinguishing whether
a separating forest uses it gives
\[
 A_P=C_X+A_Y,\quad B_P=B_X+C_Y,\quad
 S_P=\min\{A_X+B_Y,S_X+C_Y,C_X+S_Y\}.
\]
Hence $\gamma_P\le\gamma_X+\gamma_Y$. In a tree of $Q(X,Y)$ exactly
one branch connects the two new vertices. The other branch attaches at
one end or splits into two components. Substitution of the diamond costs
and Lemma~\ref{lem:states} give the last identity.
\end{proof}

\begin{cor}[Sharpness]\label{cor:sharp}
For every $k\ge2$ there is a simple 2-connected cubic graph $G_k$ of
order $10k$ with $\ml(G_k)=k$.
\end{cor}
\begin{proof}
The block $Z=Q(\DD,\DD)$ has order ten and $C_Z=1$ by
\eqref{eq:parallel}. Connecting through one branch and attaching the other
at the unprotected end gives $A_Z=B_Z=1$. In a separating forest neither
branch connects the two ends. Each costs at least one, and attaching
one at either end gives $S_Z=2$. Join $k$ copies of $Z$ in cyclic order,
right terminal to left terminal. In any spanning tree each copy meets at least one selected joining
edge. Its restriction is a connected tree or a separating forest,
so it contributes at least one leaf. Omit one
joining edge and use single protection at the two end blocks and double
protection at the others. This gives $k$ leaves. The joining edges lie on
a cycle through all blocks, and no internal edge is a bridge.
\end{proof}

\subsection{A common representation of the two objectives}
Attach a fixed pendant vertex at each protected terminal and omit the
pendant vertices themselves from the count. This represents $C$ by a
connected tree problem, and \eqref{eq:parallel} does the same for $m$.
A fragment avoiding the root may therefore be restored separately in
these two trees. If the root crosses the boundary, keep its exterior
endpoint and take the first edge of the new connection there as the new
root. On restoration, return the pendant edge or the edge to the parallel
branch to its original port. A single smaller closure suffices if each
tree can be restored at a cost of at most $b$ extra leaves and the
replacement saves at least $10b$ vertices.

\section{The core of a minimal counterexample}\label{sec:core}

Suppose Theorem~\ref{thm:local} fails. Choose a counterexample of minimum
order and, subject to this, maximize the number of pairwise vertex-disjoint
diamonds in its closure. Here a diamond is a simple subgraph
isomorphic to $K_4$ minus one edge. We retain this choice through
Section~\ref{sec:assemble}. The secondary choice will be used for
replacements of equal order. To construct the core we suppress only
shores of 2-edge-cuts disjoint from the two root endpoints. An edge of
the resulting core is \emph{marked} if it represents a suppressed
diamond and \emph{bare} otherwise.

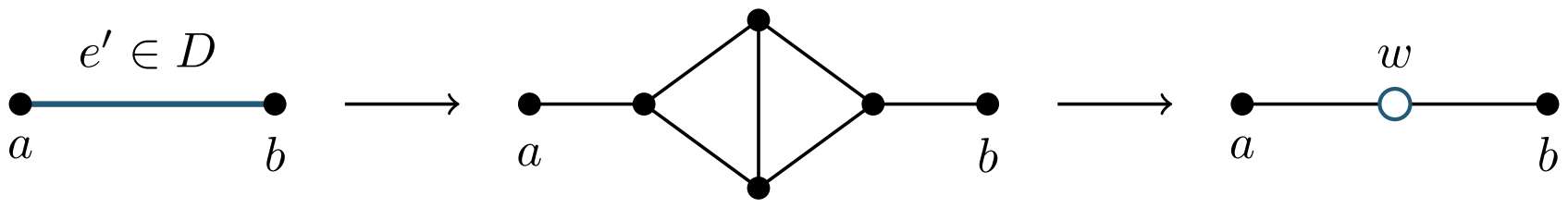
\begin{figure}[htbp]
\centering
\begin{tikzpicture}[scale=.91,line width=.68pt, every node/.style={font=\small}]
\tikzset{dot/.style={circle,fill=black,inner sep=1.65pt},marked/.style={circle,draw=ruleblue,fill=white,line width=.8pt,inner sep=2.2pt}}
\draw[ruleblue,line width=1.2pt] (0,0)--(2,0);
\node[dot,label=below:$a$] at (0,0){};\node[dot,label=below:$b$] at (2,0){};
\node at (1,.43){$e'\in D$};
\draw[->] (2.55,0)--(3.45,0);
\draw (4,0)--(4.9,0)--(5.8,.66)--(6.7,0)--(5.8,-.66)--(4.9,0);
\draw (5.8,.66)--(5.8,-.66) (6.7,0)--(7.6,0);
\foreach \x/\y in {4/0,4.9/0,5.8/.66,5.8/-.66,6.7/0,7.6/0}{\node[dot] at (\x,\y){};}
\node at (4,-.4){$a$};\node at (7.6,-.4){$b$};
\draw[->] (8.15,0)--(9.05,0);
\draw (9.6,0)--(12,0);
\node[dot,label=below:$a$] at (9.6,0){};\node[dot,label=below:$b$] at (12,0){};
\node[marked,label=above:$w$] at (10.8,0){};
\end{tikzpicture}
\caption{Three representations of a marked edge $e'=ab\in D$.
The core $H$ retains $ab$ (left). In the closure $G$ a copy of
$\DD$ joins $a$ to $b$ (middle). If $e'\notin N$, the auxiliary graph
$J$ uses the path $awb$ (right), with a new vertex $w$.}\label{fig:diamond}
\end{figure}

\begin{lemma}\label{lem:core}
For this minimal counterexample there are a simple 3-edge-connected
cubic graph $H$, an edge $e$ of $H$
and a set $D\subseteq E(H)\setminus\{e\}$ such that the closure $G$ is
obtained from $H$ by inserting a diamond on each edge in $D$, with root
$e$. Write $h=|H|$, $d=|D|$ and $n=|G|$. Then $n=h+4d$.
\end{lemma}
\begin{proof}
Suppose first that the terminals $u,v$ are adjacent in $R$. Let $a,b$
be their respective other neighbors. If $a=b$, the remaining edge at
this common neighbor is a bridge. Thus $a\ne b$. Deleting $u,v$ gives
a block $Y$ whose closure replaces the two parallel edges and their
endpoints by a single edge. Distinguishing whether the original edge
$uv$ is used gives
\[
 C_R=C_Y,\quad S_R=S_Y,\quad
 A_R=\min\{B_Y,S_Y\},\quad B_R=\min\{A_Y,S_Y\}.
\]
For the separating state the edge $uv$ is absent. Using both other
attachments gives $S_Y$. Omitting one isolates a protected terminal
and costs $1+A_Y$ or $1+B_Y$. Neither improves $S_Y$, by the bounds
in the proof of Lemma~\ref{lem:states}. When only $u$ is protected,
a tree using $uv$ can attach
the pair from $b$ or use both attachments with a separating forest of
$Y$. Attaching only from $a$ incurs a leaf at $v$ and cannot improve
the minimum. Omitting $uv$ costs $C_Y+1\ge B_Y$. Consequently
$\ps(R)=\ps(Y)$, contrary to minimality.

A 2-edge-cut containing the root makes $R$ a series composition of
smaller blocks, contrary to \eqref{eq:series}. For any other 2-edge-cut
let $X$ be the shore containing neither root endpoint. The two cut edges
have distinct endpoints on either shore, since otherwise there is a
bridge. Each shore is a two-terminal block. Thus
$|X|\ge10C_X+4\gamma_X$.

If $\gamma_X=1$, replace $X$ by a diamond. Restoring $X$ costs at most
$C_X$ in each of the four states, by Lemma~\ref{lem:states} and
$A_X=B_X=C_X+1$. If $|X|>4$, this gives a smaller counterexample.
Hence $X$ is a diamond. If $\gamma_X=0$, replace $X$ by a bare edge.
When the edge is used, restore a connecting tree. Otherwise use a
single attachment or a separating forest of cost $C_X$. This preserves
external connectivity and adds at most $C_X$ to either objective.

If the contraction duplicates the root, the parallel copy is
permitted, since deletion of the root leaves a simple block.
If it would duplicate a nonroot edge, absorb that edge and its
endpoints into $X$. The adjacent-terminal identities above
preserve $C_X$ and $\gamma_X$. Absorbing a root endpoint would give a
2-edge-cut through the root. Each absorption adds two vertices to
$X$, so eventually the contraction is admissible, contradicting
minimality.

\step{Suppression and the distinguished edge}
We have proved that every shore of a 2-edge-cut avoiding both root
endpoints is a diamond. Distinct such shores are disjoint. Indeed the
two degree-three vertices of a diamond have all their neighbors in
it, and a terminal has only one outside neighbor. A triangle meeting
the diamond must therefore be one of its two triangles. A second
diamond meeting it must use both triangles and hence coincide with it.

Suppress each of these shores, replacing its two attachments and the
shore by a single edge, as in the middle and left panels of
Figure~\ref{fig:diamond}. Two disjoint shores cannot be joined by an
edge, since their union would then be a larger shore away from the
root (or have no edge to the root side). The two exterior ends of
each suppression are distinct. Neither endpoint of $e$ is removed
and $e$ itself is never replaced. Thus $e$ is a bare edge of $H$.
This assertion concerns the suppression map. It makes no assumption
about membership of $e$ in a diamond of the original closure.

Suppression preserves cubicity and bridgelessness. A 2-edge-cut of
the resulting graph lifts to one in $G$ by placing any diamond on
a crossing edge on the root side. A cut through $e$ was already
excluded. Otherwise its far shore would be a diamond containing an
unsuppressed vertex, contrary to the choice of the shores. Thus $H$
is 3-edge-connected. If two vertices are joined by parallel edges,
their two remaining incidences would form a 2-edge-cut unless the
vertices make up the entire graph. In that exceptional multigraph
there are three parallel edges. Both nonroot edges must carry
diamonds since $G$ is simple. Then $R=Q(\DD,\DD)$ has
$\ps(R)=10=|R|$ by Corollary~\ref{cor:sharp}, so this case cannot
occur in the counterexample. Each suppression removed four vertices,
giving $n=h+4d$. Since $H$ is simple and cubic, $h\ge4$.
\end{proof}

\subsection{Comparing fragments with a specified root}

Cut out a fragment with $k$ incident half-edges, called its \emph{ports}.
Several ports may have the same endpoint. When the endpoints on a
shore are distinct, we call these degree-two vertices its \emph{terminals}
and identify each port with its terminal when there is no ambiguity.
For a spanning forest of the exterior record the selected half-edges and
their partition according to the components of the forest. Each component
must meet a selected port. Unselected ports may lie in any component.
For a fixed partition, contracting each exterior tree to one vertex
preserves the tests for connectivity and acyclicity. Counting a selected
half-edge at its exterior endpoint allows us to compute the internal
contribution separately. Diamonds on boundary edges that are left in
place belong to the exterior. A replacement must serve both objectives,
although the two restorations may differ.

\begin{lemma}\label{lem:girth}
The core $H$ has girth at least five.
\end{lemma}
\begin{proof}
We first exclude cores of order at most six, then triangles and copies
of $K_{2,3}$. For the remaining squares we treat roots off the square
before roots on it.

The only simple cubic graph of order four is $K_4$. At order six the
complement is a 6-cycle or two triangles, giving the triangular prism
and $K_{3,3}$. Computational Lemma~\ref{ck:start} excludes these cases.

The three exterior neighbors of a triangle are distinct, since otherwise
there is a 2-edge-cut. Suppose the triangle has no internal root and
contains $t$ marked edges. For $t=1$, contract it to a vertex and put
the diamond on the external edge opposite the marked edge. For
$t=0,2,3$, contract it to a vertex without adding a diamond. In order
$t=0,1,2,3$ the savings in vertices are $2,2,10,14$ and the increases
in cost are at most $0,0,1,1$, respectively. The boundary comparisons
are given in Appendix~\ref{app:core}. Computational Lemma~\ref{ck:rootcap}
handles the internal root. This excludes triangles.

If opposite vertices of a 4-cycle share an exterior neighbor, we have a
$K_{2,3}$. Its three ports have distinct exterior neighbors, since a
coincidence gives a 2-edge-cut or the whole core is $K_{3,3}$. For an
internal root apply Computational Lemma~\ref{ck:rootcap}. Otherwise
replace the fragment by one vertex. For any two ports the two Hamilton
paths between them together cover all six edges, each omitting two.
With $t$ marks we may choose one omitting at most
$\min\{2,\lfloor t/2\rfloor\}$ marked edges. Attach each unused diamond
at one end. With a single attachment, use that port as an end of the
path, so that the other end replaces the leaf at the contracted vertex.
With three attachments, take any two as ends. Now use
$10\min\{2,\lfloor t/2\rfloor\}\le4+4t$.

\step{A square with four distinct exterior neighbors}
The preceding reduction leaves only this case. Its exterior is connected, since two components would require
at least six boundary edges. First suppose the root is not internal.
For a bare cycle $abcd$ replace it by adjacent vertices $x,y$ receiving
the arms of $a,c$ and of $b,d$, respectively. The result is simple and
bridgeless. Indeed the exterior is connected, and every exterior bridge
has arms on both sides.

If a tree uses $xy$, restore a spanning path of the cycle, choosing
adjacent ends that maximize the number of selected arms at the ends.
With one arm, or two arms at opposite ports, the path contributes one
leaf. In all other cases it contributes none. These are exactly the
costs at $x,y$. If $xy$ is absent,
each new vertex uses at least one arm. With two selected arms take a
perfect matching of the cycle that separates them. With three, isolate
the port on the side using only one arm, leaving a path on the other
three vertices. With four, exactly one of the three exterior trees meets
both $x$ and $y$. Take a perfect matching of the cycle that does not pair
the two arms of this tree. Each construction yields a tree at no extra cost.

\step{Marked squares with no internal root}
With two or three marks, group adjacent pairs so that at most one marked
edge crosses the groups. Assign the two groups to two adjacent new
vertices. For four marks also insert a diamond between the new vertices.
For $t=2,3,4$ the respective savings are
$(4+4t)-2=10,14$ and $(4+16)-6=14$. To compare costs, fix the set
of selected arms and the partition induced on them by the replacement
forest. Appendix~\ref{app:other-exterior} verifies that the original
fragment admits a forest of the same type with at most one extra leaf.
Keeping this partition preserves the tree after gluing the exterior.
The two cost increases therefore contribute at most $6+4=10$.

If only $01$ is marked, join the exterior ends at $0,1$ directly and
those at $2,3$ through a diamond. When the direct edge is used, go
through the original diamond on $01$ and realize the three possible
types of attachment of the new diamond on $23$. When it is unused,
deleting the bare edge $23$ leaves a spanning path from $2$ to $3$
realizing the same types. If the direct edge duplicates a nonroot edge,
the parallel pair with its endpoints has costs $(1,1,0,2)$. Replacing it
by a diamond restores simplicity at a cost of two vertices. A parallel
root is permissible. The remaining obstruction is an exterior bridge
separating $01$ from $23$, treated in Computational Lemma~\ref{ck:exterior}.

\step{An internal root}
Finally let the root lie on the 4-cycle. If any of the other three edges
is marked, try two adjacent vertices with two arms each, allowing a
diamond on one nonroot edge. For a bare 4-cycle use the two adjacent
vertices without a diamond or try two paired connections, at most one
carrying a diamond. An equal-order replacement
of this last kind adds a disjoint diamond. The simple core is now
triangle-free. Each inserted diamond has just two exterior edges,
at nonadjacent terminals, so no triangle crosses its boundary.
Thus the old closure has exactly $2d$ triangles. Every diamond
contains two triangles, and the $d$ inserted diamonds are disjoint.
The old maximum is therefore exactly $d$. The replacement retains
all $d$ and adds one. A parallel copy of the new root is harmless
since deleting the root leaves a simple block. Computational
Lemma~\ref{ck:rootcap} covers the possible root positions and bridge
cuts. In one case we take the exterior bridge as the new root.
\end{proof}

\section{Nontrivial 3-edge-cuts of the core}\label{sec:cut}

We show that a nontrivial cut would force equality in the cost
estimates on both shores. A second closure then contradicts those
equalities. In this section $F,X$ denote the two shores, and
$\delta=|F|-10b$ denotes the excess of the order of a shore over ten
times its base cost. We evaluate $C,m,\ps$ on a rooted closure by
deleting its root. A 3-edge-cut is nontrivial if both shores contain
at least two core vertices.

\begin{lemma}[Three-terminal costs]\label{lem:three}
Each shore of a nontrivial 3-edge-cut of $H$ has at least nine vertices.
For an expanded shore, all the increments defined below are nonnegative,
and at least two of the three increments for two components with all
ports selected are at most one.
\end{lemma}
\begin{proof}
By 3-edge-connectivity the shores are connected and have distinct
cut endpoints on each side. An internal bridge would have at most one
port on one side and would yield a cut of size at most two. In a core
shore of order $s$, the edges and paths of length two give
$(3s-3)/2+3s-6$ distinct unordered pairs of endpoints by the girth
condition. Comparison with $\binom{s}{2}$ and the oddness of $s$ give
$s\ge9$.

Assign each diamond on a cut edge entirely to one shore as an extension
of the corresponding arm. Number the ports on each shore $0,1,2$ in
the order prescribed by the cut edges. Select a nonempty set of
half-edges and a spanning forest in which each component meets a selected
half-edge. Count leaves after adding the selected half-edges. The
\emph{base cost} $b$ is the minimum for a connected tree with all three
half-edges selected. A \emph{base-cost tree} attains this minimum.
An arm extended by a diamond ends at its distal terminal. Throughout
a comparison, we include every such extension in the order of its
assigned shore. Write each minimum cost as $b$ plus an increment,
using infinity for an impossible state. For $\{i,j,k\}=\{0,1,2\}$ use
the following notation.
\begin{itemize}
\item $k_i$ denotes the connected increment when only $i$ is omitted,
and $s_i$ the connected increment when only $i$ is selected.
\item $u_i$ denotes the two-component increment for $i\mid jk$ with all
ports selected, and $v_i$ the increment when just $j,k$ are selected
and separated.
\item $w$ denotes the increment for three separate components, all ports
selected.
\end{itemize}
Joining components and adding half-edges cannot increase the cost.
Adding and removing a half-edge in turn gives
\begin{gather*}
 k_i\in\{0,1\},\qquad
 \max\{k_j,k_k\}\le s_i\le1+\min\{k_j,k_k\},\\
 \max\{k_i,\min\{u_j,u_k\}\}\le v_i\le1+\min\{u_j,u_k\}.
\end{gather*}
Here $k_i\le v_i$ follows by joining the two components. With three
components there are at least two different pairs that can be joined,
so $w$ is at least the median of the $u_i$.

In a tree attaining $b$, let $a$ be the common vertex of the three
paths between pairs of terminals. If $a\ne i$, cut the first edge
from $a$ toward $i$. Counting half-edges, $a$ had degree three, so at
most one new leaf appears. Hence at least two $u_i$ are at most one.
Moreover, $k_i=1$ exactly when $i$ is a leaf before protection in every
base-cost tree. In this case $u_i\le1$. The same arguments apply when
two fixed pendant vertices have been added on a connected shore, with
their own contributions omitted.

When joining shores, the selected cut edges must form a tree on the
components of the two forests. With all three edges selected, one shore
can be connected and the other split three ways, or both can split in
two with distinct partitions. The latter option costs at most two above
the sum of the base costs.
\end{proof}

\begin{lemma}[Order of an unrooted shore]\label{lem:shore}
Distribute the diamonds on the cut edges between the shores. Suppose
$F$ has no internal root and at least one of its arms has no added
diamond. Put $\delta=|F|-10b$ and
\[
 \mathcal I=\{i\mid k_i=1,\ u_i>0,\ \text{and }u_j>0\text{ for some }j\ne i\}.
\]
Then $\delta$ is a positive odd integer. If $\mathcal I\ne\varnothing$, then $\delta\ge5$.
If $|\mathcal I|\ge2$, then $\delta\ge9$.
\end{lemma}
\begin{proof}
The other shore contains at least nine core vertices, so every test
graph below is smaller than the counterexample.

Suppress a port $i$ without an extended arm, joining its two neighbors
by an edge and keeping $j,k$ as terminals. The neighbors are distinct
and nonadjacent, by the absence of triangles at core vertices. The
original core shore has no bridge and any bridges in the extended arms
separate $j,k$. Thus we have a simple block, possibly with a parallel
root in its closure. Restore $i$ by subdividing the new edge if used,
or by attaching $i$ at a neighbor otherwise. Protecting $i$ incurs no
extra cost. It follows that $10b\le10C\le |F|-1$, and $|F|$ is odd.

Next join the three ports to a new vertex, optionally inserting a
diamond on arm $j$. The order increases by one or five. The closure is
simple and bridgeless, since the other arms supply detours around arm
bridges. Root the connection at $i$ and denote increments on the
opposite side by primes. The increment for double protection is
\begin{equation}\label{eq:cutcost}
 c=\min\{k_j+k'_j,k_k+k'_k,u_j,u_k,u'_j,u'_k\}.
\end{equation}
One real connection gives the first two terms. With two, the root
terminal on the split shore cannot be alone, giving the last four.
A single vertex has all $k'_i=0$ and no finite $u'_i$. With a diamond on
arm $j$ the base cost is zero, $k'_j=1$, the other two $k'$ vanish, and
the only finite two-component increment is $u'_j=1$. These values
follow by using a path through the diamond or attaching it at one end.

If two indices belong to $\mathcal I$, take them as $j,k$ and close by a single
vertex. Then $c\ge1$. If there is just one, take it as $k$, choose
$j$ with $u_j>0$, and add the diamond on arm $j$. Again $c\ge1$.
Applying $10C\le\ps$ to the smaller blocks proves both bounds. We also
record that if $\delta=1$, closure by a single vertex at any choice of root
connection forces $C=m=b$, since the order is $10b+2$.
\end{proof}

\begin{prop}\label{prop:cyclic}
The core $H$ has no nontrivial 3-edge-cut. In particular it is cyclically
4-edge-connected.
\end{prop}
\begin{proof}
\step{Step 1. Excluding a root on the cut}
Suppose the root is cut edge $i$. Distribute the cut diamonds arbitrarily.
The root arm is bare, so Lemma~\ref{lem:shore} applies to both shores.
Subtract $b+b'$ from $C,m$ to obtain $c,\mu$. By \eqref{eq:cutcost},
$c\le1$, since any $k$ equal to one has the corresponding $u\le1$.
Also $\mu\le c+1$. It suffices to prove $6c+4\mu\le \delta+\delta'$.

\emph{Case $c=1$.} Both $u_j,u_k$ are positive on both shores, and each
of $j,k$ lies in at least one of $\mathcal I,\mathcal I'$. Thus $\delta+\delta'\ge10$, enough if
$\mu=1$. If $\mu=2$, all the $u$'s on both shores are positive.
Otherwise use the root and both other edges, pairing a zero split with
a different split of cost at most one on the opposite shore. Also
$k_i=k'_i=1$. Indeed, if one vanishes, use a connected tree on that
shore with just $j,k$ and on the other protect the root end and use
the cheaper of the splits at $j,k$. This gives $\mu\le1$. Hence both
sets contain $i$, and at least one contains another index. Thus
$\delta+\delta'\ge5+9=14$.

\emph{Case $c=0$.} Only $\delta=\delta'=1$ needs attention, since both are
positive odd integers. Now $\mathcal I=\mathcal I'=\varnothing$. We prove $\mu=0$.
\begin{itemize}
\item If all three $k$'s on one shore are zero, it realizes every
zero-cost connected state of a single closing vertex. Use the equality
case of Lemma~\ref{lem:shore} on the opposite shore. A single vertex
with just one attachment would cost one and cannot occur in that witness.
\item Otherwise each shore has a zero $u$. If two zero splits have
different indices, use the root and the two other connections. The
only remaining possibility is that the unique zero $u$ on both sides
has the same index $p$. Since both sets $\mathcal I,\mathcal I'$ are empty, on each side
only $k_p$ equals one.
\item If $p\ne i$, use $u_p$ with root protection on one shore and
$k'_i=0$ on the other. If $p=i$, consider a zero-increment witness for
$m$ after closure by one vertex at root $i$. With one nonroot connection
and no root, the vertex or the shore pays at least one. With both
nonroot connections and no root, one needs $u_j,u_k$ or $v_i$, all
positive. Using only the root costs one at the closing vertex, and
using all three requires $w\ge1$. Thus the root and exactly one other
connection are used, giving $v_j=0$ or $v_k=0$. Pair this with the
opposite zero $k'$ of the same index.
\end{itemize}

\step{Step 2. The order of the shore avoiding the root}
Let $X$ contain the root and let $F$ be the other shore. Assign all
cut diamonds to $X$ initially. For $C$ attach fixed pendant vertices at
the ends of the deleted root. For $m$ use the parallel construction
$C(Q(R,\DD))=m(R)$, again with fixed pendant vertices at the new
terminals. In either case the modified exterior $Y$ is connected since
the core shore has no bridge.

Suppose $\mathcal I$ is empty or is $\{p\}$. Replace $F$ by a single vertex,
with a diamond on arm $p$ in the second case. We show that restoring
$F$ adds at most $b$ leaves while keeping the exterior forest fixed.
\begin{enumerate}
\item With all arms used and the replacement connected, take a base-cost
tree. If just $i$ is missing and the replacement is connected, retain the
state whenever it pays for $k_i$. Otherwise $k_i=1$ and $i\notin \mathcal I$.
The exterior has partition $j\mid k$. On adding arm $i$ the exterior
partition becomes $j\mid ik$ or $k\mid ij$. Use $u_i$ if it vanishes.
Otherwise $u_j=u_k=0$, and one can choose the split distinct from the
exterior partition. Adding an exterior half-edge does not raise the cost.
\item With just $i$ used, the replacement costs at least one. If $s_i=2$,
then $k_j=k_k=1$ and at least one of $u_j,u_k$ vanishes, since otherwise
$j,k\in \mathcal I$. For example, if $u_j=0$, then $v_k\le1$. Add arm $j$ and
join $i\mid j$ to the connected exterior.
\item A single vertex cannot split. With the diamond, a split using
all three arms must have increment $u'_p=1$, and $k_p=1$ gives
$u_p\le1$. With two selected arms in separate components the central
and distal parts each pay at least one, while $v_i\le2$ on the original
shore. A three-way split is impossible.
\end{enumerate}
Both replacements are smaller and admissible. The exterior is
connected, its bridges separate ports, and the replacement joins all
three arms. With $\mathcal I=\varnothing$ we save $|F|-1\ge10b$ vertices.
With $\mathcal I=\{p\}$ we save $|F|-5\ge10b$ by Lemma~\ref{lem:shore}.
Both contradict minimality. Hence $|\mathcal I|\ge2$ and $\delta\ge9$.
If $\delta\ge11$, use a single vertex. The bounds $k_i\le1$ and
$s_i\le2$ permit restoration at cost at most $b+1$, and we save at
least $10(b+1)$ vertices. Oddness therefore forces
\begin{equation}\label{eq:shore-nine}
                   |F|=10b+9,\qquad |\mathcal I|\ge2 .
\end{equation}

\step{Claim. Every edge of every nontrivial 3-edge-cut is bare}
Step~1 rules out a root on the cut. For any other cut, first assign
all its diamonds to the side containing the root. If a cut edge is
marked, move just its diamond to $F$. At least two arms of $F$ still
have no extension, so Lemma~\ref{lem:shore} applies again. The
restoration argument allows the remaining extensions in the exterior
and gives \eqref{eq:shore-nine} for this assignment as well. The two
orders would both be congruent to $9$ modulo $10$ and differ by four.
This proves the claim without any extremal choice of the cut.

Suppose two core terminals $j,k$ of $X$ are joined by an edge other
than $e$. Move both to $F$ in the core. Two cut edges disappear, two
new ones appear and the third is unchanged. Both new shores are
nontrivial, since the original shores each had at least nine core
vertices. If either new edge is the root, Step~1 applies. Otherwise
the root remains in $X$. The claim, applied to this new cut, makes
all three of its edges bare. The expanded order on the unrooted side
has increased by two if $jk$ was bare, and by six if it carried a
diamond. Both changes contradict \eqref{eq:shore-nine}. Moving adjacent
terminals of $F$ to $X$ decreases the order by two or six and gives the
same contradiction. The case $jk=e$ on the rooted side is harmless.
A later addition parallel to $e$ leaves a simple graph on deleting $e$.

\step{Step 3. Equality in the cost bounds}
Replace $F$ by one vertex to obtain $B$ with the original root. Then
$|G|-|B|=10b+8$. Both costs increase by at most $b+1$ on restoration.
Any strict improvement saves at least four in the weighted sum. Since
both orders and both weighted sums are even, we have
\[
 0<\ps(G)-|G|\le \ps(B)-|B|+10(b+1)-(10b+8)\le2.
\]
Equality holds throughout, so neither cost can improve. In particular
\begin{equation}\label{eq:shore-equalities}
\begin{gathered}
 \ps(B)=|B|,\qquad \ps(G)=|G|+2,\\
 C(G)=C(B)+b+1,\qquad m(G)=m(B)+b+1.
\end{gathered}
\end{equation}
Put $t=C(B)$ and $g=m(B)-C(B)$. Then $|X|=10t+4g-1$. Fix the objective
$L=C$ if $g=0$ and $L=m$ if $g=1$. Write $T=L(B)=t+g$ and use $b_Y$,
$k_i^Y,\ldots$ for the base cost and increments of the corresponding
exterior $Y$ from Step~2.

For each $i$ suppress the degree-two terminal $i$ in $X$, replacing
its two edges by $ab_0$ between its neighbors. Add the edge $jk$.
If a suppressed edge is the root, take $ab_0$ as root. Suppression and
edge addition preserve bridgelessness here. The neighbors were
nonadjacent, and Step~2 precludes a duplicate nonroot edge $jk$.
Also $\{a,b_0\}\ne\{j,k\}$, since otherwise $i$ would be adjacent to
both other core terminals, at least once by a nonroot edge. Thus the
resulting $B_i$ is simple after root deletion and has two fewer vertices
than $B$. Minimality implies $L(B_i)\le T-1$. Indeed for $g=0$ we have
$10C(B_i)\le10t-2$, whereas for $g=1$ the inequality
$10C(B_i)+4\gamma(B_i)\le10t+2$ forces $m(B_i)\le t$.

We restore $i$ with a protected half-edge. If $ab_0$ is not the root,
subdivide it by $i$ when it belongs to the tree, and otherwise attach
$i$ to $b_0$. Now suppose $ab_0$ is the new root and $ai$ was the old
one. For $C$, replace the protection at $b_0$ by the edge $ib_0$ and
protect $i$. For $m$, let $z$ be the new terminal adjacent to $b_0$ in
the parallel construction of Step~2. In the restored construction $z$
is adjacent to $i$ instead. If the tree uses $zb_0$, replace it by
$zib_0$. Otherwise add just $ib_0$. In both cases $i$ has degree at
least two after protection, and no old vertex becomes a leaf.

If $jk$ is unused we get a tree protecting only $i$. If it is used,
delete it while protecting $j,k$, giving a
forest with partition $j\mid ik$ or $k\mid ij$. Therefore
\begin{equation}\label{eq:cutsup}
 b_Y+\min\{s_i^Y,u_j^Y,u_k^Y\}\le L(B_i)\le T-1 .
\end{equation}
\step{Claim. The exterior base cost is $T-1$}
By \eqref{eq:shore-nine} there are two distinct indices in $\mathcal I$.
For either index $r$ we have $k_r=1$ and hence $u_r\le1$ by
Lemma~\ref{lem:three}. Choose an index $s$ with $u_s^Y\le1$ on the
exterior, using that lemma with the fixed pendants. Choose $r\in \mathcal I$
different from $s$. The partitions isolating $r$ and $s$ are distinct,
so the three selected edges join the four components into a tree.
By \eqref{eq:shore-equalities},
\[
 b+T+1=L(G)\le b+b_Y+u_r+u_s^Y\le b+b_Y+2 .
\]
This gives $b_Y\ge T-1$. The increments in \eqref{eq:cutsup} are
nonnegative, giving the reverse inequality. Thus
\begin{equation}\label{eq:base-exterior}
 b_Y=T-1,\qquad L(G)=b+b_Y+2 .
\end{equation}
A zero split on either side could be paired with a different split
of increment at most one on the other side, by Lemma~\ref{lem:three}.
Using all three cut edges would then give $L(G)\le b+b_Y+1$, contrary
to \eqref{eq:base-exterior}. Thus all $u$'s are positive, and
\eqref{eq:cutsup} forces
$s_i^Y=k_i^Y=0$ for all $i$. Joining the shores with one, two or three
edges now gives $s_i,v_i,w\ge2$ on $F$. From $s_i\le1+\min\{k_j,k_k\}$
we get $k_i=1$ for all $i$ and consequently all $u_i=1$. Truncating
increments above two, the only possible vector on $F$ is
\[
 (0,\ 111,\ 222,\ 111,\ 222,\ 2)
 \qquad\text{in the order }0,k,s,u,v,w .
\]
Also $v_i^Y\ge1$ and $w^Y\ge2$.

If $|F|=9$, there are no internal marks. Each degree-three vertex must
have a terminal neighbor, since otherwise its radius-two ball has at
least ten vertices. The six degree-three vertices use all six incidences
at the terminals. Their induced graph is a 6-cycle, and each terminal
joins an antipodal pair. Label the cycle modulo six and let $p_i$ meet
$i,i+3$. Then
\[
 p_0,0,5,p_2,2,1,p_1,4,3
\]
is a Hamilton path. Rotation supplies the other two starting ports,
contradicting $s_i=2$. Hence $b\ge1$.

\step{Step 4. A second closure of the unrooted shore}
Join the ports of $F$ to a new vertex $z$ to form $J_F$. According as the
tree degree of $z$ is one, two or three, a spanning tree costs at least
$b+s_i+1$, $b+v_i$ or $b+w$. Thus
\begin{equation}\label{eq:cutml}
                         \ml(J_F)\ge b+2 .
\end{equation}
Fix a port $i$ with neighbors $a,c$ in $F$. Delete $z,i$ from $J_F$,
add $jk$ and take $ac$ as the closing root. By Step~2 the four vertices
$a,c,j,k$ are distinct and $jk$ was absent. The girth and the diamond
construction imply that $a,c$ were nonadjacent. Suppressing $i$ in $F$
and adding $jk$ preserves connectivity and bridgelessness. The block
$R_0$ after root deletion has order $10b+8$, so $10C(R_0)\le\ps(R_0)\le10b+8$
and $C(R_0)\le b$.

Take a tree realizing $C(R_0)$, with $a,c$ protected.
\begin{itemize}
\item If $jk$ is absent, add $ai$ and protect only $i$. The real edge
replaces the protection at $a$, and removing the protection at $c$
costs at most one. Hence $b+s_i\le b+1$.
\item If $jk$ is present and $a,c$ are not both leaves before
protection, subdivide $jk$ with $z$. Attach $i$ to the leaf among $a,c$
if there is one, or to either otherwise. Removing both protections gives
a spanning tree of $J_F$ with at most $b+1$ leaves.
\item If $jk$ is present and $a,c$ are both leaves, subdivide as above
and replace both protections by the path $aic$. This gives a spanning
unicyclic graph with at most $b$ leaves. Opening the cycle at a branch
vertex contradicts \eqref{eq:cutml}. If there is no such vertex, we
have a Hamilton cycle. Deleting $z$ gives a Hamilton path in $F$ from
$j$ to $k$, contradicting $k_i=1$.
\end{itemize}
Each alternative is impossible.
\end{proof}

\section{Marked edges and intersections of short cycles}\label{sec:short}
First we show that marks cannot obstruct a short-cycle replacement.
We then classify unions of intersecting short cycles. The second
argument also has an unrooted version for Section~\ref{sec:global}.

\subsection{Separation of the marks}

The girth bound gives $h\ge10$. We count ports with multiplicity, one
for each edge leaving a fragment. Pairing two ports means joining their
exterior ends. For example, $01\,23$ pairs $0$ with $1$ and $2$ with $3$.
Diamonds left on the arms are retained. A reconnection is admissible if
the closure is bridgeless and simple, with the possible exception of
one edge parallel to the root.

\begin{checklem}[Marked fragments]\label{ck:mark}
The replacements on two adjacent core vertices, a 5-cycle or a 6-cycle
described in the proof of Lemma~\ref{lem:dist} save ten vertices after
accounting for the specified diamonds. For each permitted original root
there is a choice of replacement and new root for which
\begin{equation}\label{eq:lift}
 C(R)\le C(R')+1,\qquad m(R)\le m(R')+1.
\end{equation}
\end{checklem}

The cost comparisons use the expanded fragments. For an internal root
we test the two objectives separately on the same replacement. For an
external root we use Lemma~\ref{lem:series}. Appendix~\ref{app:patch}
gives the predicates for the enumeration. Unless otherwise specified,
ports are numbered consecutively in order of their incident vertices
in the expanded fragment, starting at zero.

\begin{lemma}\label{lem:dist}
The set $D$ is an induced matching. No endpoint of a marked edge belongs
to the closed neighborhood of a 5-cycle or lies on a 6-cycle.
\end{lemma}
\begin{proof}
By \eqref{eq:lift}, each admissible replacement gives $\ps(R)\le\ps(R')+10\le n$, a contradiction.

\step{Two nearby marks}
Deleting adjacent core vertices leaves four distinct pairwise nonadjacent
exterior ends by the girth condition. The exterior is connected, as two
components would require six arms. A bridge would separate the arms two
against two and give a nontrivial 3-edge-cut. Thus all three pairings
are admissible.

If two marks meet, take the ends $0,1$ of one of them, its diamond,
and the second diamond incident with $0$. In the expanded fragment the
four ports occur at $0$, twice at $1$, and at the distal terminal of the
second diamond. Use $01\,23$. No root is internal. If disjoint marked
edges have adjacent endpoints, the joining edge is now bare. Take its
ends $0,1$ and the two incident diamonds. Order the ports at $0,1$
first, followed by the distal terminals in the same order. Use $02\,13$.
If the joining edge is the root, make the first pair the new root.

\step{A 5-cycle}
Label the cycle $0,1,2,3,4$ in cyclic order and include the external
neighbor $5$ of $0$. In succession consider a marked cycle edge, a
marked arm, and a mark incident with a neighbor of the cycle.
In the first case the cycle has at most one mark, by the induced
matching property. Label it $12$, so that $05$ is bare. In the second
case take $05$ as the mark. In the third case all cycle edges and arms
are bare, and we include the diamond on one of the other edges at $5$.
In each case join the exterior ends at $1,2$, those at $3,4$, and the
two remaining ends at $5$. For every internal root one of the new
connections serves both inequalities in \eqref{eq:lift}.

\step{A 6-cycle}
Use cyclic labels $0,\ldots,5$. There are at most two marks on the cycle,
necessarily opposite if there are two. With just one, say $01$, use
$01\,23\,45$. We treat two opposite marks below. Once marks on the cycle
are excluded, take a marked arm at $5$ and include its diamond. Use
$01\,23\,45$ or $05\,12\,34$, retaining the other arm diamonds outside.

\step{Admissibility}
In these pairings the two ends of each pair are distinct and nonadjacent
by girth. On a 6-cycle, only antipodal positions can have equal exterior
neighbors, and two pairs cannot produce duplicate edges. For a 5-cycle
the four retained exterior neighbors are distinct. The other two
neighbors of $5$ can coincide only with exterior neighbors at $2$ or
$3$, which are in different pairs. No exterior vertex has more than two
ports. A disconnected exterior would consist of two three-port components,
both singletons by Proposition~\ref{prop:cyclic}, which is impossible.
A bridge splitting the ports three against three is crossed by every
pairing. In a two-against-four split the smaller side is a single vertex
whose ports are not paired together. The closure is therefore bridgeless.

\step{Two opposite marks on a 6-cycle}
Let the marks be $01,34$. Replace the fourteen vertices by the pairing
$01\,23\,45$ with one diamond on the first pair. By a half-turn an
internal root can be taken to be $12$ or $23$. In both cases make the
connection $23$ the new root. Otherwise retain or transfer the root at
the boundary as above.

The retained diamond connects its ends, attaches at one end, or splits
into two trees attached at opposite ends, with costs $0,1,2$. Contract
the exterior trees and treat a through diamond as a connection. The
selected connections must form a tree on these contracted vertices.
For an internal root, $C$ counts both new root half-edges without using
the root, whereas $m$ protects one end or uses the root. For each
partition try all subsets of the four bare cycle edges and, for each
original diamond, a through path or a path attached at either end.
Among these $16\cdot3^2=144$ choices at least one has internal leaf
count plus cycle rank at most one above the smaller cost. There are
$120$ cases without an internal root, and $75$ for $C$ and $170$ for
$m$ at each of the two internal roots. These choices suffice as witnesses
without having to realize every optimum.
\end{proof}

If $d>0$, the endpoints of the nonbacktracking walks of length at most
three from a marked endpoint are all distinct. Two walks that first
diverge away from the start would give a cycle of length at most four.
Divergence at the start would give a cycle of length at most six through
the marked endpoint. Thus $h\ge1+3+6+12=22$. If $d=0$, Computational
Lemma~\ref{ck:start} excludes $h\le18$. Henceforth $h\ge20$.

\subsection{Small induced fragments}

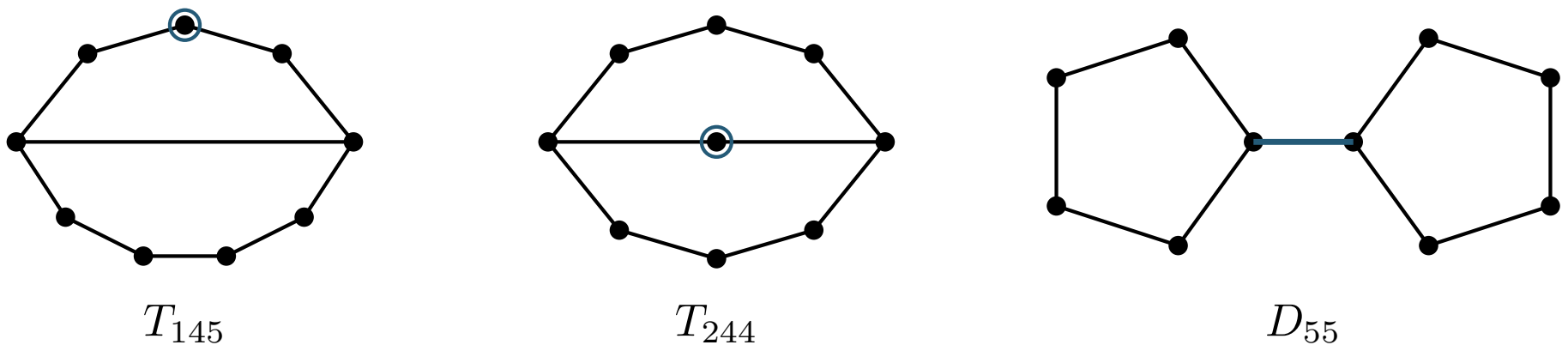
\begin{figure}[htbp]
\centering
\begin{tikzpicture}[font=\small,thick,v/.style={circle,fill,inner sep=1.5pt}]
\begin{scope}
\draw (0,0) node[v]{}--(2.6,0) node[v]{};
\draw (0,0)--(.55,.68) node[v]{}--(1.3,.9) node[v]{}--(2.05,.68) node[v]{}--(2.6,0);
\draw (0,0)--(.38,-.58) node[v]{}--(.98,-.88) node[v]{}--(1.62,-.88) node[v]{}--(2.22,-.58) node[v]{}--(2.6,0);
\draw[ruleblue] (1.3,.9) circle(3.3pt);
\node at (1.3,-1.4){$T_{145}$};
\end{scope}
\begin{scope}[xshift=4.1cm]
\draw (0,0) node[v]{}--(1.3,0) node[v]{}--(2.6,0) node[v]{};
\foreach \i in {1,-1}{
\draw (0,0)--(.55,{\i*.68}) node[v]{}--(1.3,{\i*.9}) node[v]{}--(2.05,{\i*.68}) node[v]{}--(2.6,0);}
\draw[ruleblue] (1.3,0) circle(3.3pt);
\node at (1.3,-1.4){$T_{244}$};
\end{scope}
\begin{scope}[xshift=8.7cm]
\foreach \x/\shiftangle in {0/0,2.45/180}{
\begin{scope}[shift={(\x,0)},rotate=\shiftangle]
\draw (0:.84) -- (72:.84) -- (144:.84) -- (216:.84) -- (288:.84) -- cycle;
\foreach \ang in {0,72,144,216,288}{\node[v] at (\ang:.84){};}
\end{scope}}
\draw[ruleblue,line width=1.3pt] (.84,0)--(1.61,0);
\node at (1.225,-1.4){$D_{55}$};
\end{scope}
\end{tikzpicture}
\caption{The circled vertices are the first choices for adjoining a
neighbor to $T_{145}$ and $T_{244}$. In $D_{55}$ the heavy edge joins
two disjoint pentagons. Each degree-two vertex has one omitted arm.}
\label{fig:small-shapes}
\end{figure}

Let $T_{ijk}$ consist of three internally disjoint paths of lengths
$i,j,k$ with the same two ends. A fragment of type $(a,b)$ has $a$
vertices and $b$ ports.
Figure~\ref{fig:small-shapes} shows the two nine-vertex theta
graphs used in the extension test, together with the exceptional
ten-vertex shape with a bridge.

\begin{checklem}[Ten-vertex reductions]\label{ck:ten}
Let $K$ be a connected induced subgraph of $H$ of minimum degree at least
two, with all internal edges bare.
\begin{enumerate}
\item If $|K|=10$ and $K$ is not a cycle, it has four, six or eight
ports. With no internal root all three cases admit an admissible
reconnection satisfying \eqref{eq:lift}. With an internal root the
same holds for four or six ports.
\item A fragment of type $(8,4)$ or $(9,5)$ admits such a reduction
after adjoining two or one vertices, respectively, even with an
internal root. The same holds after adjoining one vertex to a copy of
$T_{145}$ or $T_{244}$ avoiding the root. The additional internal edges
used in these extensions must be bare.
\end{enumerate}
Each reduction saves ten vertices. In the unrooted setting the same
external-root constructions restore a spanning tree with at most one
additional leaf or give a Hamilton cycle.
\end{checklem}

The enumeration and the tests for coincident ends and exterior bridges
are given in Appendix~\ref{app:patch}. By minimality the indicated
fragments cannot occur when the hypotheses apply.

\begin{prop}[Short-cycle classification]\label{prop:short}
Let $\EE_e$ be the family of 5- and 6-cycles of $H$ avoiding the edge
$e$. They may contain root endpoints. Group the cycles by the transitive
closure of vertex intersection. The union of each group is a single
5-cycle, a single 6-cycle, $T_{144}$ or $T_{333}$.
\end{prop}
\begin{proof}
In the unique shape of type $(8,4)$ and the four shapes of type $(9,5)$,
every vertex lies on an internal 5- or 6-cycle. In the eight-vertex
shape all lie on 5-cycles. Thus Lemma~\ref{lem:dist} ensures that the
edges required for extension are bare, including any edge between the
two added vertices in the eight-vertex case. Every vertex of $T_{145}$
or $T_{244}$ also lies on a 5- or 6-cycle. If both root ends occur in
such a nine-vertex fragment the root is an extra chord, leaving at most
five ports. Similarly a ten-vertex union that acquires the root on
passing to its induced graph has at most six ports. Computational
Lemma~\ref{ck:ten} therefore applies. Boundaries of size at most three
are excluded by Proposition~\ref{prop:cyclic}, since the fragment
contains a cycle and at least ten core vertices remain outside.

\step{Generating unions}
In a cubic graph two intersecting cycles share an edge. Starting with an
induced fragment, read a further short cycle with a new vertex from a
common oriented edge. At each step use an unused old vertex or a new
vertex numbered in order of discovery. Consecutive old vertices must
already be adjacent. On closing the cycle test maximum degree three and
girth at least five. Additional induced edges can only decrease the
boundary of a forbidden fragment.

Starting with a 5-cycle gives four unions, one excluded as $T_{145}$.
Starting with a 6-cycle gives seven, of which one has type $(8,4)$, two
are nine-vertex shapes admitting extensions and one is a ten-vertex case. The survivors
are $T_{144},T_{233},T_{234},T_{333}$. An extra chord leaves at most
three ports for $T_{233}$ and four for the eight-vertex shapes, so these
survivors are induced. Adding a cycle with a new vertex to the four
shapes in the stated order gives $14,9,19,7$ unions, respectively.
Each contains an excluded fragment. Cycles entirely on the old vertices
are precisely the appropriate pairs of paths. This ends the enumeration
without bounding the order of $H$.

\step{The remaining two reductions}
Neither $T_{233}$ nor $T_{234}$ has an internal root. The root may
be a boundary arm. All internal and boundary edges are bare. Equal or adjacent exterior ends of the first
give a forbidden $(8,4)$ or $(9,5)$ fragment. For the second they give
$(9,5)$ or $(10,6)$. In the last case, if neither added vertex is adjacent
to the original 5-cycle, they attach to internal vertices of the same
four-edge path at distance at most two. The edge joining the new vertices
then lies on a cycle of length at most five. Thus the required internal
edges are bare in every case.

Deleting either fragment leaves a connected exterior. Otherwise each
component needs at least three ports and a three-port component would
be a singleton, contrary to the distinctness of the ends. Each side
of an exterior bridge has at least three ports, since a two-port side
would also be a singleton. With five ports we can therefore pair any
two and join the other three to a new center. With six, every full
pairing crosses each bridge cut. These reconnections are admissible.
We work in the two tree representations of Section~\ref{sec:state},
counting an arm to a pendant vertex or the parallel construction as an
external attachment.

Figure~\ref{fig:theta-reduce} shows both replacements. A numeral
on the right denotes the exterior end of the arm at that numeral
on the left. Each box denotes a whole diamond.

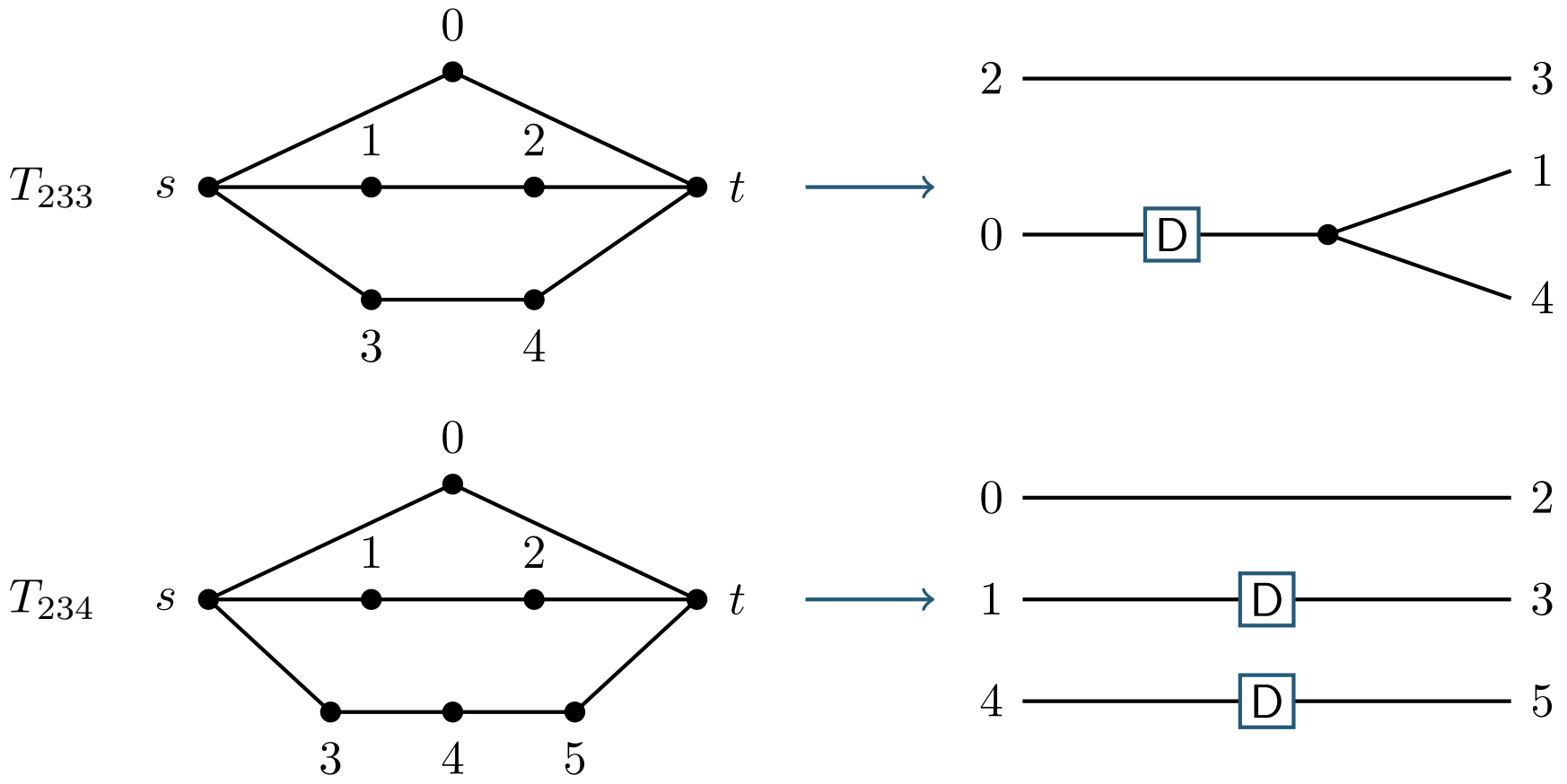
\begin{figure}[htbp]
\centering
\begin{tikzpicture}[font=\small,thick,
 v/.style={circle,fill,inner sep=1.55pt},
 dia/.style={draw=ruleblue,rectangle,inner sep=2pt,fill=white}]
\foreach \y/\lab in {0/233,-3.04/234}{
\begin{scope}[yshift=\y cm]
\node at (-1.15,0){$T_{\lab}$};
\draw (0,0) node[v,label=left:$s$]{} -- (1.8,.85) node[v,label=above:$0$]{} -- (3.6,0) node[v,label=right:$t$]{};
\draw (0,0)--(1.2,0) node[v,label=above:$1$]{}--(2.4,0) node[v,label=above:$2$]{}--(3.6,0);
\draw[->,ruleblue] (4.4,0)--(5.35,0);
\end{scope}}
\draw (0,0)--(1.2,-.83) node[v,label=below:$3$]{}--(2.4,-.83) node[v,label=below:$4$]{}--(3.6,0);
\draw (0,-3.04)--(.9,-3.87) node[v,label=below:$3$]{}--(1.8,-3.87) node[v,label=below:$4$]{}--(2.7,-3.87) node[v,label=below:$5$]{}--(3.6,-3.04);
\draw (6,.8) node[left]{$2$}--(9.6,.8) node[right]{$3$};
\draw (6,-.35) node[left]{$0$}--(8.25,-.35) node[v]{}--(9.6,.12) node[right]{$1$};
\node[dia] at (7.1,-.35){$\DD$};
\draw (8.25,-.35)--(9.6,-.82) node[right]{$4$};
\foreach \yy/\i/\j in {-2.29/0/2,-3.04/1/3,-3.79/4/5}{
\draw (6,\yy) node[left]{$\i$}--(9.6,\yy) node[right]{$\j$};}
\foreach \yy in {-3.04,-3.79}{\node[dia] at (7.8,\yy){$\DD$};}
\end{tikzpicture}
\caption{The upper replacement saves two vertices. The lower one
preserves order and introduces two disjoint diamonds. The original
arms, omitted on the left, are reconnected as shown on the right.}
\label{fig:theta-reduce}
\end{figure}

\step{Excluding $T_{234}$}
Write the paths as $s0t,s12t,s345t$. Pair $02$ directly and put a
diamond on each of $13,45$. If $02$ is used, restore the three lines
by $0t2,1s3,45$. Otherwise use $12t0s3,45$ for the two diamonds.
In each case the paths are disjoint and cover the eight vertices.
A through path, a path attached at one end, or a path cut in two
realizes the corresponding diamond state at no extra cost. The order is
unchanged. If the root crosses the boundary, its transfer keeps the
exterior endpoint fixed. The new closure is bridgeless and deleting
the new root leaves a simple connected block, even if the root now
lies in a 2-edge-cut. The $d$ old diamonds survive and the two new
ones are disjoint from them and from each other. This contradicts
the secondary choice, since the old maximum was $d$.

\step{Excluding $T_{233}$}
Write the paths as $s0t,s12t,s34t$. Join $23$ directly and attach
$1,4$ to a new center, with a diamond on the arm from the center to $0$.
Five vertices replace seven. For the center and diamond the possible
selected port partitions and their minimum costs are
\[
\begin{array}{c|cccccccccc}
\text{partition}&1&4&14&0&0|1&0|4&01&04&0|14&014\\ \hline
\text{cost}&1&1&1&1&2&2&0&0&1&0
\end{array}.
\]
For instance, in state $14$ the diamond hangs from the center. In
state $0|14$ it can hang from port $0$.

If $23$ is unused, take the path $0s34t21$ or its image under
$s\leftrightarrow t$, $1\leftrightarrow4$, $2\leftrightarrow3$.
Attach a single port at an end, use a through path for $01,04$, and
cut it for $0|1,0|4$. For $14$ attach from $1$ and also use the arm
at $4$. For $014$ use all three arms. For $0|14$ use $0s3,12t4$.

If $23$ is used and $4$ is not, realize $23$ by $2t43$ and use $1s0$
as a through, pendant or split path. The case of an unused $1$ is
symmetric. If $23$ is used and $1,4$ are both selected, we may change
the partition inside, keeping the exterior forest fixed.
\begin{enumerate}
\item For $14|23$ and $0|14|23$ the original cost is at least one.
After contraction of exterior trees, $14,23$ are the two edges of a
tree on three vertices. Exactly one pair among $1,2,3,4$ belongs to
the same exterior tree, one port from each edge. Port $0$, if selected,
is a pendant attachment.

If the pair is $12$ or $34$, use $1s3,2t4$. Attach $0$ to its arm
if selected, otherwise to $s$ as a leaf. If the pair is $13$ or $24$,
use $1s0t2,34$. Omitting the arm at $0$ for the moment gives a tree
without internal leaves. If the arm was selected, restore it and delete
the edge $0s$ or $0t$ on the resulting cycle. Vertex $0$ retains degree
two and at most one other leaf is created.
\item For $014|23$ the cost can be zero. Of the five ports exactly
one pair lies in the same one of the four exterior trees, with one
member in each group. Try $012|34$ using $1s0t2,34$ and the arm at $0$,
or $013|24$ using the star from $s$ to $0,1,3$ and the path $2t4$.
Neither has internal leaves. At least one of these two partitions
separates the coincident pair, giving a connected acyclic union.
\end{enumerate}
Both costs are preserved or reduced, and the order falls by two.
This completes the classification.
\end{proof}

\section{A partial matching meeting the short cycles}\label{sec:matching}

A matching \emph{meets} a cycle if it contains an edge of that cycle.
We first replace intersecting cycles by disjoint prescribed cycles
in a graph $X$. After modifying $X$ at the marks we apply a matching
theorem. Undoing the modifications in reverse order will give a
matching in $H$.

\begin{lemma}\label{lem:substitution}
The theta graphs of Proposition~\ref{prop:short} can be replaced
simultaneously to give a simple 3-edge-connected cubic graph $X$ with a
family of pairwise vertex-disjoint prescribed cycles. Any matching that
covers the new vertices and meets the prescribed cycles lifts to one
meeting $\EE_e$, preserving the selected exterior edges. Marked edges
and their endpoints are unchanged.
\end{lemma}
\begin{proof}
Retain the isolated 5- and 6-cycles. In $T_{333}$ write the paths as
$sa_ib_it$, $i=0,1,2$. Keep the six arms and prescribe the replacement
cycle
\[
                  a_0b_1a_2b_0a_1b_2a_0 .
\]
Figure~\ref{fig:333} specifies the correspondence of the arms.

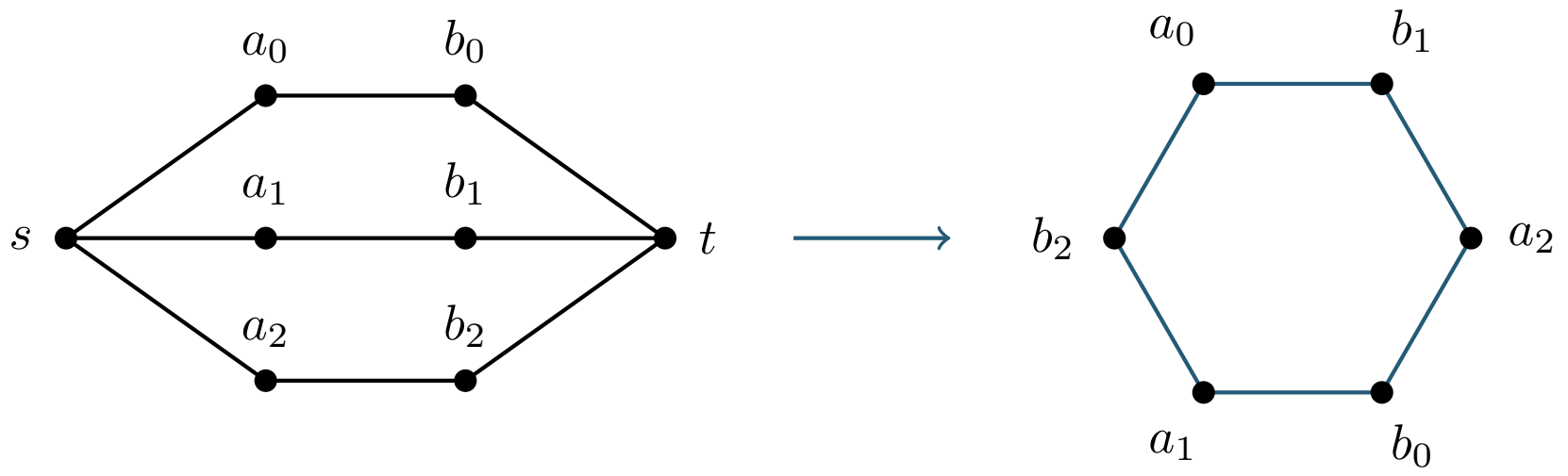
\begin{figure}[htbp]
\centering
\begin{tikzpicture}[thick,font=\small,v/.style={circle,fill,inner sep=1.6pt}]
\node[v,label=left:$s$] at (0,0){};
\node[v,label=right:$t$] at (4.2,0){};
\foreach \y/\i in {1/0,0/1,-1/2}{
\draw (0,0)--(1.4,\y) node[v,label=above:$a_{\i}$]{}--(2.8,\y) node[v,label=above:$b_{\i}$]{}--(4.2,0);}
\draw[->,ruleblue] (5.1,0)--(6.2,0);
\begin{scope}[shift={(8.6,0)}]
\draw[ruleblue] (120:1.25)--(60:1.25)--(0:1.25)--(-60:1.25)--(-120:1.25)--(180:1.25)--cycle;
\foreach \angle/\id in {120/a_0,60/b_1,0/a_2,-60/b_0,-120/a_1,180/b_2}{
\node[v] at (\angle:1.25){};\node at (\angle:1.68){$\id$};}
\end{scope}
\end{tikzpicture}
\caption{Replacing $T_{333}$ by one prescribed hexagon. Each of
the six labeled vertices keeps its exterior arm. Consecutive vertices
on the right come from different paths on the left.}
\label{fig:333}
\end{figure}

A matching meeting this cycle uses zero, two or four exterior edges.
\begin{itemize}
\item With none, take $sa_0,b_0t,a_1b_1,a_2b_2$ in the original graph.
\item With two, the alternating bipartition shows that the exterior
ends on the cycle are $a_i,b_j$. If $i=j$, take the first and last
edges of one other path and the middle edge of the remaining path.
If $i\ne j$, take $sa_j,b_it$ and the middle edge of the third path.
\item With four, the two remaining vertices are adjacent on the
replacement cycle, hence $a_i,b_j$ with $i\ne j$. Take $sa_i,b_jt$.
\end{itemize}
Each extension covers the fragment and meets at least two different
original paths, hence each of the three original cycles.

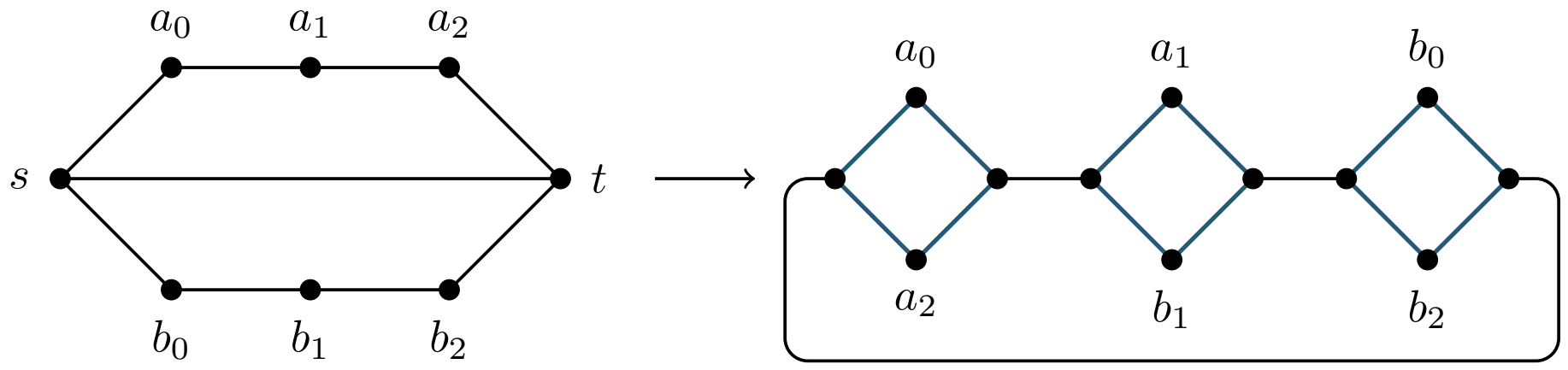
\begin{figure}[htbp]
\centering
\begin{tikzpicture}[scale=.86,line width=.7pt,font=\small]
\tikzset{port/.style={circle,fill=black,inner sep=1.65pt}}
\begin{scope}
\draw (0,0)--(1,1)--(2.25,1)--(3.5,1)--(4.5,0)--(3.5,-1)--(2.25,-1)--(1,-1)--cycle;
\draw (0,0)--(4.5,0);
\node[port,label=left:$s$] at (0,0){};
\node[port,label=right:$t$] at (4.5,0){};
\foreach \i/\x in {0/1,1/2.25,2/3.5}{
\node[port,label=above:$a_{\i}$] at (\x,1){};
\node[port,label=below:$b_{\i}$] at (\x,-1){};
}
\end{scope}
\draw[->] (5.35,0)--(6.25,0);
\begin{scope}[xshift=7cm]
\foreach \x/\a/\b in {0.7/a_0/a_2,3/a_1/b_1,5.3/b_0/b_2}{
\draw[ruleblue,line width=.95pt] (\x-.73,0)--(\x,.73)--(\x+.73,0)--(\x,-.73)--cycle;
\node[port,label=above:$\a$] at (\x,.73){};
\node[port,label=below:$\b$] at (\x,-.73){};
\node[port] at (\x-.73,0){};
\node[port] at (\x+.73,0){};
}
\draw (1.43,0)--(2.27,0) (3.73,0)--(4.57,0);
\draw[rounded corners=5pt] (-.03,0)--(-.48,0)--(-.48,-1.64)--(6.48,-1.64)--(6.48,0)--(6.03,0);
\end{scope}
\end{tikzpicture}
\caption{Replacing $T_{144}$ (left) by three prescribed squares
(right). Each $a_i$ or $b_i$ retains its original exterior edge, omitted
in both drawings. The unlabeled vertices on the right join consecutive
squares, including the link from the last square to the first.}\label{fig:144}
\end{figure}

In $T_{144}$ let the long paths be $sa_0a_1a_2t$ and $sb_0b_1b_2t$,
with short edge $st$. Put the six ports into pairs
\[
              (a_0,a_2),\qquad(a_1,b_1),\qquad(b_0,b_2).
\]
As in Figure~\ref{fig:144}, place each pair at opposite vertices of a
square. Join the other two vertices of each square to the preceding and
following squares, one edge to each. Prescribe all three squares. If
both original arms on one square are selected, the remaining two
vertices must also be matched externally, missing the square. By parity
we therefore have either no selected original arms or two from distinct
pairs. The following table supplies all thirteen extensions. Number the
ports $a_0,a_1,a_2,b_0,b_1,b_2$ from $0$ to $5$. Number the four
edges from $s$ to $t$ along the first long path $0,1,2,3$, those along
the second $4,5,6,7$, and $st$ by $8$. Each string lists indices.
\[
\begin{array}{c|rrrrrrr}
\text{exterior ports}&\varnothing&01&12&03&13&23&04\\
\text{interior edges}&1346&346&057&268&036&168&247\\ \hline
\text{exterior ports}&24&34&05&15&25&45&\\
\text{interior edges}&147&027&258&035&158&134&
\end{array}
\]
In each column the internal edges cover precisely the vertices still
unmatched, once each, and meet both original pentagons. We need only
one extension for each allowed choice of arms.

The exterior of each original fragment is connected. Otherwise the six
arms would have to split into two triples, both incident with singleton
components by cyclic 4-edge-connectivity, contrary to $h\ge20$.
Each replacement is connected, so its exterior remains connected after
all replacements. The resulting graph is simple and cubic. A cut of size
at most two that does not split a replacement gives the same cut in the
original graph. Splitting a replacement hexagon uses up both edges, and
the connected exterior forces all six vertices onto one side. For a
split square, the other two squares and the exterior are connected,
giving the same contradiction. If whole squares are on different sides,
the edges between squares already use up the cut, but the exterior
meets all three. Thus $X$ is 3-edge-connected. All marked endpoints
lie outside the fragments by Lemma~\ref{lem:dist}. The extensions only
require the replacement vertices to be covered.
\end{proof}

\begin{lemma}[Partial matching]\label{lem:match}
There is a matching $N\subseteq E(H)$ meeting every member of $\EE_e$. Write
$x=|N\cap D|$. The $2p$ vertices uncovered by $N$ belong to distinct
marked edges, and
\begin{equation}\label{eq:match}
                      x+p\le\lfloor d/3\rfloor .
\end{equation}
\end{lemma}
\begin{proof}
Work in the graph $X$ of Lemma~\ref{lem:substitution}. When $d=0$,
prescribe any edge for inclusion in the perfect matching below. When
$d=1$, prescribe an edge adjacent to the marked one. For $d=2,3$,
redirect just two marked edges to a vertex of degree four as described
below. Split this vertex into two adjacent vertices and prescribe their
joining edge. The two marks are avoided, and even if a third is used
we have $p=0$ and $x\le\lfloor d/3\rfloor$. Every prescribed cycle is
nonspanning even without added vertices, since $h\ge20$ and each original
fragment has a nonempty exterior.

Assume $d\ge4$. Delete the marked edges and add a vertex $z$ adjacent
to their $2d$ endpoints. The resulting graph $Y$ is 3-edge-connected.
Indeed on any nonempty shore avoiding $z$ and smaller than $V(X)$ each
crossing mark still contributes one edge to the cut, and each internal
mark contributes two more. The cut of $V(X)$ has size $2d$. The same
argument applies when only two marks are redirected.

Apply the detachment theorem of Nash-Williams in the form of
Jord\'an and Szigeti~\cite[Theorem~6.2 of the BRICS report]{js}. Detach only $z$, distributing
its edges among new vertices. Write $d=3j+r$ with $0\le r\le2$, so that
$j=\lfloor d/3\rfloor\ge1$.
Use the following numbers of vertices of degrees three and four,
respectively,
\[
 (2j,0)\quad(r=0),\qquad(2j-2,2)\quad(r=1),\qquad(2j,1)\quad(r=2).
\]
In each case the degree sum is $2d$ and every degree is at least three.
There are more than two vertices, excluding the two-vertex exception.
Only $z$ is detached. Its degree $2d\ge8$ excludes the other exception,
a cut vertex of degree six split into two vertices of degree three.
Thus some distribution preserves 3-edge-connectivity.
Each marked endpoint receives a single new arm, so there are no loops
or multiple edges.

Figure~\ref{fig:detach} illustrates the degree specification for $d=5$.
The detachment theorem selects the distribution of the arms.

\begin{figure}[htbp]
\centering
\begin{tikzpicture}[thick,font=\small,v/.style={circle,fill,inner sep=1.6pt}]
\foreach \i in {0,36,...,324}{\draw (0,0)--(\i:1.08);}
\node[v] at (0,0){};
\draw[->,ruleblue] (1.45,0)--(2.55,0);
\foreach \x in {3.2,4.6}{
\begin{scope}[xshift=\x cm]
\foreach \a in {90,210,330}{\draw (0,0)--(\a:.65);}
\node[v] at (0,0){};
\end{scope}}
\begin{scope}[xshift=6.1cm]
\foreach \a in {45,135,225,315}{\draw (0,0)--(\a:.78);}
\node[v] at (0,0){};
\end{scope}
\draw[->,ruleblue] (7,0)--(8.1,0);
\draw (8.5,.6)--(9,0)--(8.5,-.6) (10.8,.6)--(10.3,0)--(10.8,-.6);
\draw[ruleblue,line width=1.4pt] (9,0) node[v]{}--(10.3,0) node[v]{};
\node at (0,-1.44){$\deg(z)=2d=10$};
\node at (4.6,-1.44){$3+3+4$};
\node at (9.65,-1.44){$4\ \longrightarrow\ 3+3$};
\end{tikzpicture}
\caption{Detachment at $z$ for five marks. Only the degree-four
vertex of the middle drawing is split on the right. Its two new ends
are joined by the heavy edge, which can be prescribed in the matching.}
\label{fig:detach}
\end{figure}
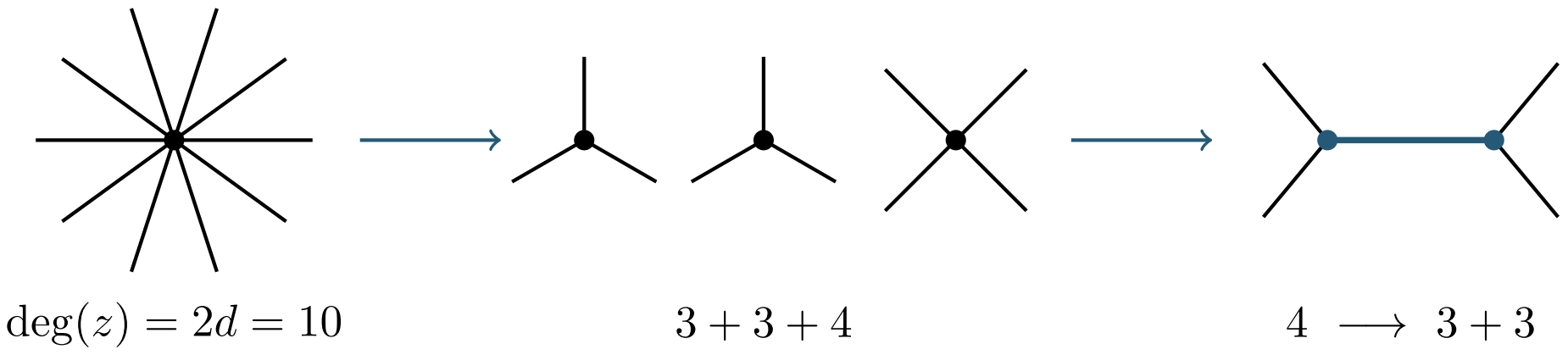

Replace each degree-four vertex by an edge with two old arms at each
end, preserving 3-edge-connectivity. To see that this is possible, delete
the vertex. The remainder is connected, as each component would need
three arms. Each bridge separates the arms two against two. All bridges
give the same bipartition, since bridge cuts are compatible whereas
distinct bipartitions of type $2+2$ cross. Choose a different bipartition
for the new endpoints, or any one if there is no bridge. A cut of size
at most two keeping the new endpoints together would survive contraction.
If it separates them, it uses the new edge. Keeping the remainder on
one side requires two additional arms. Splitting it would require exactly
one bridge and no further arm, contrary to the choice. Repeat for the
second degree-four vertex if present. The redirected marks have
pairwise distinct endpoints. Each split distributes four distinct
neighbors between two new vertices and adds only the edge joining
them. Thus the resulting cubic graph is simple, also for $d=2,3$.

Keep the edge prescribed above for $d\le3$. For $d\ge4$ prescribe
one of the new joining edges if there is one, and any edge otherwise.
By a theorem of Kardo\v{s}, M\'a\v{c}ajov\'a and
Zerafa~\cite[Theorem~1.6]{kmz}, in a cyclically 3-edge-connected cubic
graph that is not a Klee graph, any specified edge and any family of
vertex-disjoint cycles admit a perfect matching containing the edge
and meeting every cycle in the family. Our graph is 3-edge-connected,
and the prescribed cycles are vertex-disjoint, so this settles the
non-Klee case.

A Klee graph is obtained from $K_4$ by successive expansions of
vertices into triangles. Extend a proper
3-edge-coloring of $K_4$ by giving each triangle edge the color of the
opposite arm. Any two colors still form a Hamilton cycle, since an
expansion simply lengthens its passage through the vertex. The color
class of the prescribed edge meets every nonspanning cycle. A missed cycle
would be contained in the Hamilton cycle of the other colors and would
equal it. No prescribed cycle contains an added vertex.

\step{Returning from the detached graph to $X$}
Delete the added vertices and their incident matching edges. Every
uncovered vertex is now an original endpoint of a redirected mark.
The prescribed cycles are still met, since none used an added vertex.
For $d\ge4$, each detached degree-three vertex leaves one endpoint
uncovered. A split degree-four vertex leaves none if its joining edge
is selected and two otherwise. At most one such joining edge can be
missed. In the three residue classes the respective upper bounds are
$2j,(2j-2)+2,2j$. Add back every redirected mark with both endpoints
uncovered. These edges are disjoint. If $x$ are added and $2p$
vertices remain uncovered, then $2x+2p\le2j$. For $d\le3$ the
prescription at the start of the proof gives $p=0$ and
$x\le\lfloor d/3\rfloor$ directly. Denote the resulting matching of
$X$ by $N_X$.

\step{Lifting from $X$ to $H$}
All missed vertices lie on distinct marks. Lemma~\ref{lem:dist}
puts both ends of every mark outside every replaced fragment.
Consequently $N_X$ covers every replacement vertex. Apply
Lemma~\ref{lem:substitution} in each fragment, keeping exactly the
selected exterior arms. The two choices agree even on an edge between
two fragments, since each keeps the selection made by $N_X$. Every
original fragment vertex is covered and the coverage outside is
unchanged. In particular the lifted matching $N_H$ satisfies
\[
 N_H\cap D=N_X\cap D,\qquad
 V(H)\setminus V(N_H)=V(X)\setminus V(N_X),
\]
where $V(M)$ denotes the vertices covered by a matching $M$ and the
two complements are identified in the common exterior. Thus $x,p$
are unchanged and $N_H$ meets every cycle of $\EE_e$. Set $N=N_H$.
\end{proof}

\section{Components containing branch vertices}\label{sec:branch}

Use the lifted matching $N\subseteq E(H)$ of Lemma~\ref{lem:match}.
The uncovered vertices prevent the complement from being a union of
cycles. Our aim is to bound the leaf cost of each component containing
such vertices, allowing one specified attachment to another component.
Subdivide each edge of $D\setminus N$ once in $H$ to form $J$, as in
the right panel of Figure~\ref{fig:diamond}. Put
$s=|J|=h+d-x$ and $F=J-N$. Every vertex has degree two or three in $F$.
The degree-three vertices are precisely the $2p$ uncovered original
endpoints. Call a component containing such a vertex a \emph{branch
component}. The others are cycles. Edges between components belong to
$N$. Suppressing the subdivision vertices leaves a cycle in each
component, so every nonempty proper collection of components has at
least four edges to its complement.

A cycle component of length at most six has no subdivision and must
use the root. Indeed marked endpoints lie on no original 5- or 6-cycle,
and every such cycle avoiding the root meets $N$. There is at most
one such component, called the \emph{root cycle} $K$. If it exists, open it at the root and protect
both ends of the resulting path, at cost zero. We then seek a doubly
protected tree of $J-e$, with the same definition of $C$ allowing
degree-two vertices elsewhere. In the absence of $K$ we seek an
ordinary spanning tree of $J$, with no terminal protections.

For a branch component $U$, let $n_U$ count its original vertices,
$k_U$ its subdivision vertices, $2p_U$ its degree-three vertices and
$q_U$ its edges to other components. The number of odd-degree vertices
in each component is even, and $\sum_U p_U=p$. Measure cost in units
of one tenth of a leaf. To see the budget, observe that
$n-s-10x=3d-9x\ge9p$ by \eqref{eq:match}. Thus even after allowing a
leaf for each of the $x$ matched marks, we can assign one unit to each
vertex of $J$ and nine more per pair of uncovered vertices. Set aside
half a unit for each edge leaving $U$. These contributions bound the
boundary term $Q_0/2$ in \eqref{eq:mid7} together with the contribution
of $K$. The amount available within $U$ is
\begin{equation}\label{eq:mid4}
                 W_U=n_U+k_U+9p_U-\tfrac12q_U .
\end{equation}

\begin{lemma}\label{lem:branch}
Every branch component $U$ satisfies at least one of the following.
\begin{enumerate}
\item There is a spanning tree $T$ of $U$ with $10\ell(T)\le W_U$.
\item We have $W_U\ge17$, and $U$ has a Hamilton path starting at
the endpoint of an edge leaving $U$. Using this edge leaves just one
leaf in $U$, and omitting it leaves two.
\end{enumerate}
\end{lemma}
\begin{proof}
The marks incident with the degree-three vertices are distinct and lie
in $F$, so $k_U\ge2p_U$. Each degree-three vertex has two further
neighbors on bare edges, neither a marked endpoint. Each such neighbor
has degree two before subdivision in the complement of the matching
and is counted at most twice. Counting the degree-three vertices, their
marked partners and at least $2p_U$ other neighbors gives
$n_U\ge6p_U$ and $q_U\le n_U-2p_U$. Consequently
\begin{equation}\label{eq:mid5}
               W_U\ge10p_U+n_U/2+k_U\ge15p_U .
\end{equation}

Any connected graph of minimum degree two and maximum degree three with
$2p_U>0$ degree-three vertices has a spanning tree with at most $p_U+1$
leaves. Start with a longest path. If it does not span, its ends are
nonadjacent, since otherwise the resulting cycle can be opened at a
neighbor of an outside vertex and extended. Each end has an extra edge
to the path. The two extra edges are distinct because the ends are
nonadjacent. The path on $v$ vertices already has $v-1$ edges, so
the induced connected graph has at least $v+1$ edges and cycle rank
at least $(v+1)-v+1=2$. Repeatedly enter an unused
vertex from the current set and extend a path through unused vertices
as far as possible. Its last vertex has a nonpredecessor edge to the
enlarged set. The induced cycle rank increases by at least one, while
adding just the entering edge and the path to the tree creates at most
one leaf. The final cycle rank is $p_U+1$, so at most $p_U-1$ extensions
are needed.

For $p_U\ge2$, \eqref{eq:mid5} gives $W_U\ge10(p_U+1)$. Suppose now
that $p_U=1$. Suppress the subdivision vertices. The two degree-three
vertices $a,b$ are uncovered endpoints of distinct edges of the induced
matching $D$, so they are nonadjacent in $H$. Tracing paths from them
gives either three paths with common ends or two cycles joined by a
path. In either case every $a$--$b$ path has length at least two.
Every cycle through a branch vertex
has length at least seven before subdivision. If $c_U$ counts the edges
of $N$ internal to $U$, then
\begin{equation}\label{eq:mid6}
              q_U=n_U-2-2c_U,\qquad W_U=10+n_U/2+k_U+c_U .
\end{equation}
We need only consider $W_U<20$.

\step{Two cycles joined by a path}
Both cycles have length at least seven and the joining path has length
at least two, so $n_U\ge15$. At each branch vertex at least one cycle
edge is bare. Cutting one such edge on each cycle gives a Hamilton path
retaining every subdivision vertex. If none of the candidate neighbors
has an outgoing edge, at least one matching edge is internal, since
every candidate is matched. But then $W_U\ge10+15/2+2+1>20$.

\step{Three paths with common ends}
Their lengths $i,j,k$ have pairwise sums at least seven. Hence
$n_U=i+j+k-1\ge10$ and $W_U\ge17$ by \eqref{eq:mid6}. Each branch
vertex has two neighbors along bare edges. At least three distinct
vertices occur among these four incidences, since otherwise there is
a 4-cycle. Any one can start a Hamilton path. Cut its bare edge at one
end and the first edge of a different path at the other end, using the
third path to connect the two remaining segments. If the second cut encounters a
subdivision vertex, cut only the edge incident with the branch vertex.

If no candidate has an outgoing edge, then $c_U\ge2$. For $n_U\ge12$
this implies $W_U\ge20$. For $n_U=10,11$ every path has length at most
five. Two internal vertices on the same path are at distance at most
three, so cannot support a matching chord. Two on different paths are
joined through $a$ or $b$ by a path of length at most five, since the
sum of the two path lengths is at most ten. A chord would give a cycle
of length at most six through a marked endpoint. Thus $c_U=0$, again
a contradiction.
\end{proof}

\section{Pairing and assigning the ordinary cycles}\label{sec:ge}

Set aside the branch components and the root cycle $K$ if present,
and denote their collection by $\RR$. The remaining components, called
\emph{ordinary cycles}, have length at least seven. Retain all matching
edges between these cycles and from them to $\RR$. Form a simple
graph whose vertices are just the ordinary cycles. Two vertices are
adjacent if a matching edge joins their cycles. Edges into $\RR$ do
not enter this graph. We keep all actual edges and their endpoints for
the boundary counts and the construction of paths.

We seek groups with paths spanning two or more cycles. In particular,
two cycles of length seven have only fourteen units between them.
A path through both would cost twenty units on its own, but only ten
if we can attach one end to another group. The next decomposition
isolates the odd components in which pairing alone leaves a cycle over.

Apply the Gallai--Edmonds decomposition~\cite{west} to the resulting
simple graph, which may be disconnected or empty. Let $D_*$ consist of
the vertices missed by some maximum matching, let $A_*$ be their external
neighborhood and let $C_*$ be the remaining vertices. Each component of
$D_*$ is factor-critical, meaning that deleting any vertex leaves a
perfect matching. The vertices of $A_*$ can be matched to distinct
components of $D_*$, and $C_*$ has a perfect matching. Set
\[
                         Q_0=\sum_{U\in\RR}q_U .
\]
Here $q_K=|K|$ when $K$ exists, since it has neither chords nor
subdivision vertices. Edges within $\RR$ can only make $Q_0$ an
overestimate of the number of edges from ordinary cycles to $\RR$.

\subsection{Effective lengths and boundary estimates}

A \emph{port} of an ordinary cycle is an endpoint of a matching edge
leading to a different component of $F$. A single cycle spanning $J$
can be opened directly, since $s\ge20$. We henceforth assume every
ordinary cycle is nonspanning. Let $t$ be its length including subdivision
vertices and $q$ its number of ports, including those leading to $\RR$.
Call a cycle short in this section if $7\le t\le9$, and long otherwise.
Define
\[
 E=\max\{0,\min\{q,t-2\}-6,q-12\}.
\]
For a cycle $Z$ its \emph{effective length} is
\[
 \lambda(Z)=
 \begin{cases}
 \min\{t,8\}, & Z\text{ short and unsubdivided},\\
 t-1, & Z\text{ short and subdivided},\\
 t, & Z\text{ long and outside }A_*,\\
 t-\lceil E/2\rceil, & Z\text{ long and in }A_*.
 \end{cases}
\]
Call $t-\lambda(Z)$ the reserve. Every cycle has effective length at
least seven, and every long cycle at least nine. A short cycle in $A_*$
has $E\le1$, and if $E=1$ it has a unit in reserve.

Say that a group of cycles has a spanning path if their union together
with their chords and all matching edges between them has such a
path. These are the \emph{available edges} of the group. Leave a
factor-critical component of $D_*$ uncolored if it is possible to set
aside a long cycle or a triple with a spanning path and pair all its
other cycles. Give each remaining component a distinct color. For a
colored component $B$, let $b(B)$ count its edges to all other components
outside $B$, including those in $\RR$. Two ports are \emph{compatible}
if the cycle and its chords admit a spanning path with these ends.

For a set of colors $X_0$ and a vertex $a\in A_*$, form a graph on
the colors of $X_0$ seen at $a$. Two ports are adjacent if their vertices are joined by an edge
of the cycle in $J$, with all subdivisions retained. Join two distinct
colors if they occur at adjacent ports. Deleting that cycle edge
gives a spanning path with the two ports as ends. Let
$\eta_a(X_0)$ be zero for the empty graph, one for a nonempty
disconnected graph, and two for a nonempty connected graph. In the
disconnected case at least two cycle positions have no edge to $X_0$.
Thus in every case the number of edges from $a$ to $X_0$ is at most
$6\eta_a(X_0)+E_a$. All edges leaving a colored component go to $A_*$
or $\RR$, the latter contributing at most $Q_0$ in total. Summing the
boundaries and writing $y_+=\max\{y,0\}$ gives
\begin{equation}\label{eq:mid7}
 3\Bigl(|X_0|-\sum_{a\in A_*}\eta_a(X_0)\Bigr)
 \le \frac12\sum_{a\in A_*}E_a+
 \frac12\sum_{B\in X_0}(6-b(B))_++\frac12Q_0 .
\end{equation}

\subsection{Components with small boundary}

\begin{lemma}\label{lem:centres}
In a factor-critical graph $P$ of order at least three, at least three
vertices $v$ have the following property. There is a neighbor $u$ of
$v$ such that $P-\{u,v,b\}$ has a perfect matching for every neighbor
$b\ne u$ of $v$.
\end{lemma}
\begin{proof}
Take an odd ear decomposition starting with an odd cycle through
a specified vertex $z$~\cite[Theorem~6 and its proof]{goemans}.
Indeed the two near-perfect matchings missing $z$ and a neighbor
of $z$, respectively, give an even alternating path between them.
The edge joining them closes the initial odd cycle, and no edge of
the matching missing $z$ crosses its boundary. Regard this first
cycle as a closed ear based at the initial single vertex $z$. Put
single-edge ears last. Each prefix is factor-critical. Among such
decompositions minimize the length of the last ear that adds vertices.
Write $x_1,\ldots,x_{2r}$ for its internal vertices and $P_0$ for the
preceding graph. Put $v=x_1$, $u=x_2$. For $b\in V(P_0)$ match
$P_0-b$ and pair the remaining ear vertices consecutively. For $b=x_i$
with $i\ge3$ odd, match $x_{2r}$ to the right endpoint of the ear,
match $P_0$ minus that endpoint, and pair the two remaining even
segments. For even $i\ge4$ the chord $x_1x_i$ would shorten the ear,
after which the segment $x_1,\ldots,x_i$ is a shorter last odd ear
adding vertices. This is impossible. Hence $x_1$ and, by symmetry,
$x_{2r}$ have the property, and neither is $z$. Repeating the argument
with one of them as the starting vertex gives a third.
\end{proof}

A colored component whose cycles do not cover $V(J)$ has boundary at least
four. Suppose its boundary is at most five and it has no subdivided
short cycle. All its cycles are short, since a long cycle could be
removed by factor-criticality. A singleton is impossible since an
unsubdivided short cycle has at least six ports. Otherwise choose three distinct centers given by
Lemma~\ref{lem:centres}. If each had at least two incident boundary
edges, there would be at least six such edges. Choose a center $v$
with at most one and let $u$ be its specified neighbor.

Delete from the cycle of $v$ the boundary port, if present, in the
compatibility graph only. The remaining graph is connected by
Appendix~\ref{app:pair}, since the cycle is unsubdivided and has at most
one chord. Partition its remaining ports into those leading to $u$ and
those leading to other neighbors within the component. Both classes
are nonempty. Indeed a nonsingleton factor-critical graph has minimum
degree at least two, since deleting the sole neighbor of a vertex of
degree one would isolate it. Connectivity gives a compatibility edge
across the partition. Write $b$ for the neighbor at the other end.
Take the corresponding path through $v$ and open the cycles at $u,b$
beside the joining edges. This gives a spanning path on the triple.
Lemma~\ref{lem:centres} permits the remaining cycles to be paired,
contrary to the color assignment.
Consequently each positive boundary deficit in \eqref{eq:mid7} costs
at most one unit and is covered by a subdivided short cycle of that
color, outside $A_*$.

If the cycles of one color cover $V(J)$, then $\RR$ is empty. A single cycle was
already handled. Otherwise any of the three centers with connected
compatibility graph gives the desired triple. Hence all three centers
must have two subdivisions, each reserving one unit. This pays the
three-unit deficit of a single unpaired cycle. This exceptional case
does not require \eqref{eq:mid7}.

\subsection{Simultaneous assignment of the colors}

At each position $a\in A_*$ form a graph with one vertex for
each color available at $a$, with two colors adjacent if they occur
at adjacent ports. Thus a position can receive an empty set, a single
vertex or the ends of one edge. A color appearing at several positions
has a distinct copy at each. Put
\[
 f=\max_{X_0}\left(|X_0|-\sum_{a\in A_*}\eta_a(X_0)\right),
\]
including the empty set in the maximum. Add $f$ auxiliary positions,
each an edgeless graph on all colors.

\begin{lemma}[Color assignment]\label{lem:color-assignment}
Let a finite family of graphs have vertices labeled by colors from a
finite set $\mathcal C$, with at most one vertex of each color in each
graph. For $S\subseteq\mathcal C$, let $\eta_i(S)$ be $0,1,2$
according as graph $i$ restricted to $S$ is empty, nonempty and
disconnected, or nonempty and connected. Suppose
$\sum_i\eta_i(S)\ge |S|$ for every nonempty $S$. One can choose in each
graph the empty set, a vertex or an edge so that every color occurs
exactly once among the chosen vertices.
\end{lemma}
\begin{proof}
We encode a simultaneous choice by a face of a join. The hypothesis
will let us fill cycles in this join one color set at a time, until
some face uses every color.

Work over $\mathbf F_2$. Regard each graph as
a family of faces consisting of the empty face, vertices and edges,
including no triangles as faces. The \emph{join} consists of the unions
of one face from each graph, with the vertex sets kept disjoint.
Write $J_S$ for the join restricted to the colors in $S$.

\step{A filling property}
Grade the vector space on the faces by their \emph{size}, so the empty
face has degree zero. The boundary of a face is the sum of all faces
obtained by deleting one vertex, with boundary zero for the empty face.
Each double deletion occurs twice, so $\partial^2=0$. A chain with
boundary zero is a cycle. We show that every cycle of degree less than
$|S|$ in $J_S$ is a boundary.

In a nonempty graph the empty face is the boundary of any vertex.
In a connected graph a cycle of degree one consists of an even set
of vertices. Pair them and sum paths joining the pairs to obtain a
chain with that boundary. For a single vertex $v$, the identity
$\partial[v]=[\varnothing]$ leaves no nonzero cycle of degree one.
Thus in factor $i$ every cycle of degree
less than $\eta_i(S)$ is a boundary. An empty graph contributes just
the empty face.

For completeness, in each degree of each factor take a basis of
boundaries, extend it to a basis of cycles and then to a basis of
all chains. The boundary maps the last complement isomorphically
onto the boundaries one degree lower. Choosing matched bases there
decomposes the complex into pairs $x\mapsto y\mapsto0$ and single
cycles $z\mapsto0$ representing a basis of cycles modulo boundaries.
Each such $z$ has degree at least $\eta_i(S)$.

A face in the join is a tuple of faces and its size is the sum of their
sizes. Its boundary acts in one coordinate at a time. Hence products of
the preceding basis elements give a basis, split into subcomplexes by
the chosen pair or singleton in each coordinate. In any product
containing a pair, fix one such coordinate and let $h$ send $y$ to
$x$ and $x$ to zero there. Then $\partial h+h\partial$ is the identity.
Terms acting in another coordinate cancel in pairs. In particular a
cycle $c$ in this product equals $\partial h(c)$. Products of single
cycles have degree at least $\sum_i\eta_i(S)\ge|S|$. This proves the
filling property.

\step{Selecting the colors}
Set $c_\varnothing$ equal to the empty face. For each nonempty $S$,
in increasing order of size, choose a chain $c_S$ of degree $|S|$ in
$J_S$ with
\[
 \partial c_S=\sum_{\alpha\in S}c_{S\setminus\{\alpha\}}.
\]
The right side is a cycle by double cancellation, of degree $|S|-1$,
so the filling property applies. Map a face to its set of colors if
they are distinct, and to zero otherwise. This map commutes with the
boundary. In the only nontrivial case, a single duplicated color,
the two deletions that remove the repetition cancel. By induction the
image of $c_S$ is the face $S$ itself. Indeed this holds for the empty
face, and for $S\ne\varnothing$ the only possible image in degree
$|S|$ is a multiple of $S$, whose boundary determines the coefficient.
Some face in $c_{\mathcal C}$ therefore uses each color exactly once.
\end{proof}

For every nonempty $X_0$, each auxiliary position contributes at least
one to the sum in Lemma~\ref{lem:color-assignment}. Its contribution
is two for a singleton and one otherwise. By the definition of $f$,
the lemma applies. An auxiliary graph has no edges, so its chosen face
contains at most one vertex. Thus at most $f$ colors are assigned to
auxiliary positions. If there are no colors, start with all positions
empty.

\step{Filling the empty positions}
Start at an empty position of $A_*$ and search the incidence graph
between $A_*$ and the components of $D_*$, including uncolored ones.
From a reached position inspect all neighboring components. Stop at a
component that is unused, assigned to an auxiliary position or assigned
to a position holding two components. Otherwise continue to its sole
recipient in $A_*$.

If no stopping component is reachable, let $P$ be the set of reached
positions. Each of its neighboring components is held singly by a distinct
position of $P$, and the starting position is empty. Hence
$P$ has at most $|P|-1$ neighbors, contrary to the Gallai--Edmonds matching saturating
$A_*$. Along a shortest path to a stopping component, give each
component to the preceding position. Every intermediate position
exchanges one component for another. A position giving up one of two
components keeps the other. The number of empty positions drops by one,
and every color previously assigned within $A_*$ stays within $A_*$.
Repeat until all positions of $A_*$ are filled.

\begin{figure}[htbp]
\centering
\begin{tikzpicture}[font=\small,thick,
 v/.style={circle,fill,inner sep=1.45pt}]
\draw[dashed,gray] (-3,0) ellipse (1.92 and 1.14);
\draw[dashed,gray] (3,0) ellipse (1.92 and 1.14);
\foreach \x/\sgn/\lab in {-3/1/B_1,3/-1/B_2}{
\begin{scope}[shift={(\x,0)},xscale=\sgn]
\draw[thin] (-1,.45) circle (.27) (-1,-.45) circle (.27);
\draw[thin] (-.73,.45)--(-.11,.35) (-.73,-.45)--(.0745,-.0955);
\draw[ruleblue,line width=1.1pt] (-1,.18)--(-1,-.18);
\draw (1.15,.35) arc (0:-328:.63);
\draw[densely dashed,gray] (1.15,.35) arc (0:32:.63);
\node[v] at (1.15,.35){};
\end{scope}
\node at (\x,-1.42){$\lab$};}
\draw[ruleblue,line width=1.1pt] (-1.85,.35)--(-.45,.35) (.45,.35)--(1.85,.35);
\draw (-.45,.35) node[v]{}--(-.88,-.15)--(-.62,-.8)--(0,-1.02)--(.62,-.8)--(.88,-.15)--(.45,.35) node[v]{};
\draw[densely dashed,gray] (-.45,.35)--(.45,.35);
\node at (0,-.3){$a$};
\end{tikzpicture}
\caption{A double assignment at $a\in A_*$. In each factor-critical
component $B_i$ choose the cycle incident with the indicated connection
to $a$ and pair the remaining cycles. Opening the three chosen cycles
at the dashed arcs gives one spanning path through them. The two
small circles in each component illustrate a remaining pair.}
\label{fig:assign}
\end{figure}
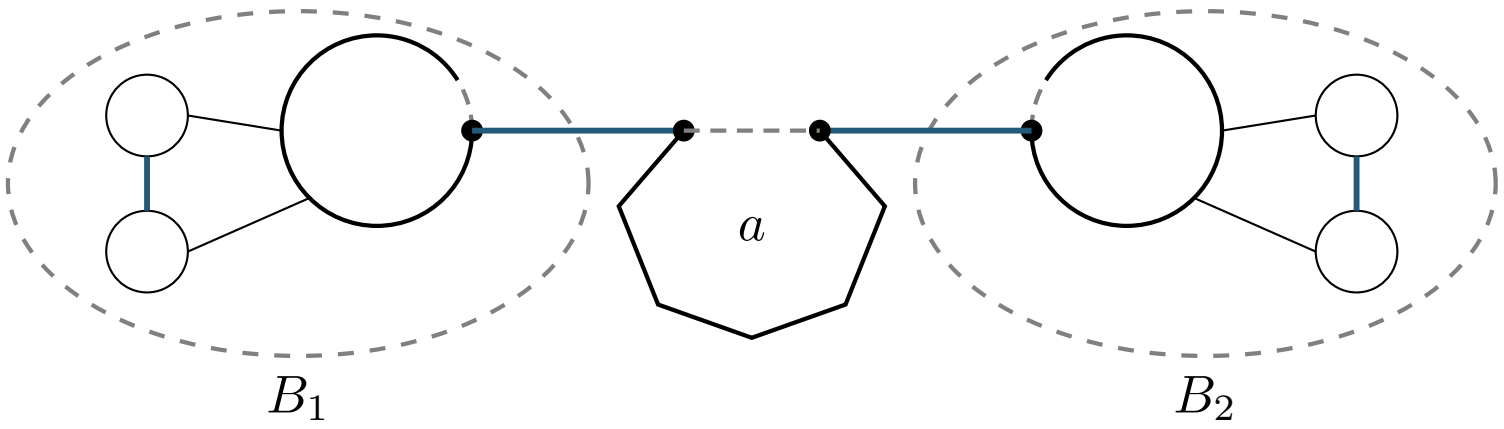

Each position now receives one component or two compatible components,
and at most $f$ colors lack an actual recipient. From each assigned
component use a cycle incident with the chosen connection and pair its
remaining cycles. Two assignments at adjacent ports form a triple with
a spanning path, as illustrated in Figure~\ref{fig:assign}. A single
assignment gives a pair. An unassigned
uncolored component leaves a long cycle or a triple and pairs the rest.
Such a long cycle belongs to $D_*$ and has effective length at least ten.
Each unassigned color leaves just one cycle of effective length at least
seven, with deficit at most three when attached by one edge.

\step{Paying for the remaining cycles}
Apply \eqref{eq:mid7} to a set attaining $f$. An unassigned color
costs at most three units beyond the effective length of its remaining
cycle. Thus the total deficit is at most $3f$. The reserve at each
$a\in A_*$ is at least $E_a/2$, by the definition of $\lambda$.
The small-boundary argument supplies the second sum from distinct
components of $D_*$, disjoint from $A_*$. In particular the same unit
is never used for both sums. Only $Q_0/2$ further units are needed. Each triple has effective length at least twenty-one and pays
for its spanning path. A single cycle can be opened beside any chosen
edge of a tree on the groups, leaving at most one leaf in the cycle.

\section{Joining cycle pairs and proving the local inequality}\label{sec:assemble}
\subsection{Exits and terminal strong components}

We now use the paths from Section~\ref{sec:ge}. Our first task is to
select an outgoing edge for every group that needs one in order to
meet its leaf bound. Our second is to make these choices acyclic.

Call a pair \emph{fixed} if a long cycle of $A_*$ receives a single
component and forms that pair with its chosen cycle. Keep these pairs.
The remaining cycles designated for pairing admit a perfect matching.
First choose as many disjoint groups of four as possible, each with a
spanning path, subject to the remaining cycles still admitting a perfect
matching. Then maximize the sum of the multiplicities between matched
partners in the remaining matching. Call a group a \emph{root group}
if its entire leaf cost can be met without specifying an outgoing edge.
Each chosen quartet has a spanning path. Each pair also has one, by
joining its two cycles and opening each beside the joining edge.
Thus every chosen quartet and every pair of effective total length at
least twenty can serve as a root group. If a single pair
spans the graph, a path through the two cycles suffices since $s\ge20$.

An \emph{exit} of a group is an edge leaving the group whose endpoint
in the group starts a spanning path of the group. By Computational
Lemma~\ref{ck:pairs}, every nonspanning pair of effective total length below
twenty has an exit. This includes edges to branch components. A pair
consisting of all ordinary cycles is still nonspanning when a branch component
is present.

\step{The directed graph of groups}
A group is now a chosen quartet, a triple, a pair, a single cycle or
a branch component. In particular a branch component in the first
case of Lemma~\ref{lem:branch} is a root group. The vertices of the
directed graph are these groups. From a pair of effective length below
twenty or a branch component requiring an exit, draw an arc for every
exit to the group containing its other endpoint. Retain the actual
edge for each arc. Root groups, single cycles and $K$ are targets and
need no outgoing arc. A \emph{terminal strong component} is a maximal
mutually reachable set with no arc leaving it.

\step{Cost of an attachment}
A path has two leaves. Joining one endpoint to its chosen target
leaves at most one within the group. Table~\ref{tab:budget} gives
the resulting lower bounds on the remaining budget, in tenths of a
leaf. In a fixed pair the long member has effective length at least
nine. The other member has effective length at least seven.

\begin{table}[htbp]
\centering\small
\caption{Budget after using one outgoing edge. The quartet row
applies after the merger in Lemma~\ref{lem:terminal}.}
\label{tab:budget}
\begin{tabular}{@{}lccc@{}}
\toprule
Group needing an exit & Budget at least & Leaves charged & Units left\\
\midrule
Unfixed pair & $7+7$ & $1$ & $4$\\
Fixed pair & $9+7$ & $1$ & $6$\\
Branch component & $W_U\ge17$ & $1$ & $7$\\
Merged quartet & $4\cdot7$ & $2$ & $8$\\
\bottomrule
\end{tabular}
\end{table}

A terminal component whose total remaining budget is at least ten
can afford to omit one exit. The only possible exception with two
or more groups is a pair of unfixed pairs.

Consider a strongly connected component with no outgoing edge consisting
of two unfixed pairs of total effective length below thirty. If one edge
is an exit for both pairs, use it just once to combine the two paths
into a two-leaf tree. If the four cycles span $J$ and $s\ge30$, use
one exit from one pair to the other, giving at most three leaves.
In this spanning case there are no other groups to support, so all
$s$ units of actual length are available.

\begin{lemma}\label{lem:terminal}
Suppose a terminal strong component consists of two unfixed pairs with
total effective length below thirty and no common exit. Suppose also that
the four cycles do not span $J$ or that $s<30$. They admit a spanning
tree with at most three leaves, one incident with an edge leaving the
four cycles.
\end{lemma}
\begin{proof}
\step{A sufficient condition}
Label the cycles $0,1,2,3$ with pairs $01,23$. Suppose some cycle $i$
has connected compatibility graph and an edge leaving the four cycles,
and the other pair has an exit to the partner of $i$. Use that exit and
open the partner cycle beside the attachment. This gives a spanning
path on the other three cycles. Cycle $i$ has ports both to the other
three cycles and to the exterior. By connectivity some compatible pair
of ports crosses this partition. Join the resulting path on $i$ to the
three-cycle path, possibly at an internal vertex. There are at most
three leaves, one available to the exterior.

\step{Existence}
At least three cycles have effective length seven, and the last has
length seven or eight in this accounting. An unfixed long cycle would
have effective length at least ten. Reorder the pairs and their members
so that the first three have effective length seven and hence seven
ports each. Let $Q$ be the number of ports of the last cycle. For
partner multiplicities $k,j$, write the remaining port counts as
\[
 p=7-k,\quad q=7-k,\quad r=7-j,\quad w=Q-j .
\]
Computational Lemma~\ref{ck:pairs} gives the following lower bounds for
the numbers of distinct exits available on the two sides of the first
pair.
\[
 \begin{cases}
 (1,2), & k=1,2,\\
 (2,3), & k=3,\\
 (\min\{2,p\},\min\{2,q\}), & k\ge4.
 \end{cases}
\]
For $k\le3$ the two bounds may be interchanged. For $k\ge4$ each
bound applies to the side with the indicated number of free ports.
For the second pair replace $k,p,q$ by $j,r,w$, respectively.
If $k=1$, all exits must lead to the
same opposite cycle. The unique partner edge occurs in every spanning
path of the pair, so free endpoints on its two sides can be chosen
independently. Exits from opposite sides to different cycles would
yield a spanning path on all four cycles, contradicting maximality of
the chosen groups of four. Each side has an exit, so this also restricts
all exits from the same side. The argument for $j=1$ is identical.

Write $a,b,c,d'$ for the multiplicities of $02,03,12,13$, respectively.
If $a,d'>0$, then $a+d'\le k+j$, since switching partners cannot increase
the total multiplicity. The same holds for $b,c$ when both are positive.
The four external port counts are
\[
             p-a-b,\quad q-c-d',\quad r-a-c,\quad w-b-d'.
\]
They are nonnegative and sum to zero or at least four. A zero sum means
that these cycles span $J$, in which case their actual total length
is below thirty. The first three compatibility graphs are connected.
Only a twice-subdivided cycle of length nine can fail connectivity at
the last position. If our sufficient condition fails, the partner of
any cycle with an external port and connected compatibility graph
cannot receive an exit from the other pair.

\step{Excluding a failed attachment}
Put the four multiplicities into the matrix
$\left(\begin{smallmatrix}a&b\\c&d'\end{smallmatrix}\right)$,
with rows $0,1$ and columns $2,3$. Let $T$ be their sum. The capacities
of the rows are both $7-k$ and those of the columns are $7-j,Q-j$.
A line is full if it attains its capacity. Its deficit counts edges
to the exterior of the quartet. Each pair of cycles has at least four
ports to the other groups, so $k\le5$ and $2j+4\le7+Q$. By the
types in Appendix~\ref{app:pair}, $6\le Q\le9$.

Each pair supplies at least three exits, at least one from each side.
Indeed for multiplicity at least four the two remaining capacities
are positive and sum to at least four. All exits go across the matrix
by terminality. There is no common exit, so their two directions use
distinct edges. If $k\ge4$, the rows supply at least four exits and
the columns at least three, although $T\le2(7-k)\le6$. Thus $k\le3$.

Assume the sufficient condition fails. At least one row is full,
since otherwise neither row could receive an exit from the columns.
Every row has sum at least four. This holds for a full row since
$7-k\ge4$. A deficient row must receive all exits from the columns
and supply at least one itself. The analogous assertion for a
deficient column holds when $Q=9$, since both column cycles then
have connected compatibility graphs.

\emph{Case $k\le2$.} We have $T\ge(7-k)+4=11-k\ge9$. If $j\ge3$,
the columns have total capacity at most ten. The total deficit is at
most $(3-k)+(10-(11-k))=2$. It must therefore vanish. The actual
length of the quartet is then below thirty, so $Q\le8$. The columns
would have capacity at most nine, whereas two full rows have sum at
least ten. It follows that $j\le2$. No column is empty, since one
column can hold at most eight edges. A zero entry would force the
two entries on the opposite diagonal to be positive with sum at least
$4+1$, contrary to the switch bound $k+j\le4$. Thus both diagonal
bounds apply, giving $T\le2(k+j)\le8$, a contradiction.

\emph{Case $k=3$.} Both rows are full and $T=8$. Each supplies at
least two exits, so neither can receive the three or more exits of the
other pair alone. This excludes $j=1$ by the single-target rule.
If $j=3$ at least ten exits are needed. The total deficit is now
$Q-1-2j$. If it vanishes, the four cycles span $J$ and hence $s<30$
by hypothesis. For $Q=9$ their actual lengths would sum to at least
$3\cdot7+9=30$. Thus $6\le Q=1+2j\le8$, forcing $j=3$, which requires
more than eight exits. A positive deficit is at least four, so $Q=9$,
$j=2$ and the deficit is exactly four. One column is full, since otherwise neither can
receive an exit. The other has sum at most $(9-2)-4=3$, contrary
to the lower bound of four. This proves the sufficient condition.
\end{proof}

\subsection{A tree on the groups}

Process all such disjoint terminal components at once. Merge those
already paid for as root groups. Merge a quartet from
Lemma~\ref{lem:terminal} into one group with the specified external edge
as its directed edge. It costs at most two leaves when attached, leaving
at least $28-20=8$ units, and at most three otherwise. Retain all
incoming edges at their original vertices. New directed edges may
lead to other newly formed groups.

Root groups, cycles to be attached singly, and $K$ are possible targets.
Among groups with no directed path to such a target, each terminal
strong component contains at least two groups, since every nontarget
has an exit to another group. Choose one group as a root and direct
the others toward it by decreasing directed distance. Omitting one
exit increases the cost by at most one leaf. By Table~\ref{tab:budget}
a quartet and one other group leave at least $8+4$ units, a branch
component and one other group $7+4$, and a fixed pair and one other
group $6+4$. Any three groups leave at least $3\cdot4=12$. Each
bound covers the ten units required. Two unfixed ordinary
pairs with less than ten units left were dealt with above. No such
unchanged pair of groups can have newly become terminal, since all
their former outgoing choices were retained.

Direct all other groups toward these roots or targets by decreasing
distance, and choose their internal trees accordingly. Each group has
at most one selected outgoing edge and following selected edges always
terminates. An undirected cycle of selected edges would need one
outgoing edge at each of its vertices and would therefore be directed,
a contradiction. Thus the selected edges form a forest. Extend it to a
tree on the groups and open each singly attached cycle beside one actual
joining edge. Additional incoming edges create no leaves. In the presence
of $K$, deleting the root preserves the required connectivity because
it lies on $K$.

\subsection{Proof of the local inequality}
\begin{proof}[Proof of Theorem~\ref{thm:local}]
Let $L_J=\ml(J)$ in the absence of $K$ and $L_J=C(J-e)$ otherwise.
Set $\rho=0$ in the first case and
$\rho=|K|-q_K/2=|K|/2$ in the second. The additional $Q_0/2$ in
Section~\ref{sec:ge} is covered by the deductions $q_U/2$ in
\eqref{eq:mid4} and by $q_K/2$ when applicable. If $s_0$ is the sum
of the lengths of ordinary cycles, we have
\[
 10L_J\le s_0+\tfrac12 Q_0+\sum_{U\text{ a branch component}}W_U
        =s+9p-\rho .
\]
Replace each subdivision vertex by a Hamilton path in a diamond,
connecting both arms or attaching at one end according to its tree
degree. This preserves the leaf count. Of the $x$ marked edges in $N$,
expand those used by the tree through the diamond and attach the others
at one end, adding at most one leaf each. Both constructions respect
the root protections. The resulting cost $L$ therefore satisfies
\[
 10L\le h+d-x+9p+10x-\rho
      =n-3d+9(x+p)-\rho\le n-\rho
\]
by \eqref{eq:match}. Without $K$ this gives $\ps(R)\le10\ml(G)\le n$.
With $K$ we have $\rho\ge5/2$ and hence
\[
 \ps(R)=10C+4(m-C)\le n-5/2+4=n+3/2 .
\]
Both $\ps(R)$ and $n$ are even, so again $\ps(R)\le n$.
Either conclusion contradicts the choice of $R$.
\end{proof}

\section{From the local inequality to the minimum leaf number}\label{sec:global}

Theorem~\ref{thm:local} is now available for every two-terminal block,
without a restriction on order. We discard the minimality assumption
of Section~\ref{sec:core}. Suppose Theorem~\ref{thm:main} fails and
let $G$ be a counterexample
of minimum order. In this section write $n=|G|$ and $L=\ml(G)\ge3$.
Since $L>\lceil n/10\rceil$ and $L$ is an integer, $n\le10(L-1)$.
For every edge $e$, Lemma~\ref{lem:states} and Theorem~\ref{thm:local}
now give
\[
 10(L-1)\le10C(G-e)\le\ps(G-e)\le n\le10(L-1).
\]
Consequently
\begin{equation}\label{eq:critical}
 n=10(L-1)\ge20,\qquad C(G-e)=m(G-e)=L-1 .
\end{equation}
We shall need equality for both single-terminal costs as well. This
requires an additional argument, since $m$ is a minimum over three states.

\subsection{Vertex deletion and edge cuts}

\begin{lemma}\label{lem:vertex}
For every edge $ab$ we have $A(G-ab)=B(G-ab)=L-1$. Moreover $G$ is
3-edge-connected and has girth at least five.
\end{lemma}
\begin{proof}
\step{The cost after vertex deletion}
Fix $v$ and write $F=G-v$ locally in this proof. This graph is connected. Let $t$ be the minimum
cost of a tree protecting all three neighbors of $v$. A tree protecting
just two costs at least $L-1$. Indeed, restoring $v$ via these two edges
gives a connected unicyclic graph. The cycle contains a branch vertex
since $G$ is not traceable, and opening it there costs at most one leaf.
Likewise, a two-component forest protecting all three ports and meeting
a port in each component costs at least $L-1$, by restoring $v$ via
all three edges. In particular $t\ge L-2$.

Join two copies of $F$ by three edges between corresponding terminals to
obtain $P$, and root any one of the three edges, say $f$. This graph is
simple and bridgeless. The other joining edges supply detours, and any
bridge of $F$ has ports on both sides and can be bypassed through the
other copy. In a doubly protected tree of $P-f$ using one joining edge,
each copy is connected with two protections. With both joining edges
used, one copy has two components and both have three protections. Hence
\[
 C(P-f)\ge\min\{2L-2,t+L-1\}.
\]
If $t\ge L-1$, both terms are at least $2L-2$. Thus
\[
 2n-2=|P|\ge\ps(P-f)\ge10C(P-f)\ge20(L-1)=2n
\]
by Theorem~\ref{thm:local} and \eqref{eq:critical}. Hence $t<L-1$,
which together with $t\ge L-2$ gives $t=L-2$.

\step{Both single-terminal costs}
In a tree attaining $t$, let $j$ of the three terminals be leaves
before protection. If $j\le1$, attach $v$ to a terminal, choosing the
leaf if present, to obtain at most $L-1$ leaves. If $j=2$, connect $v$
to those two leaves and open the resulting cycle, again obtaining at
most $L-1$ leaves. Thus all three terminals are leaves. Designate one
of them $a$, connect $v$ to the other two and open the cycle at the
common branch vertex of the three terminal paths. The resulting tree
avoids $av$, keeps $a$ as a leaf, and has at most $L$ leaves. Interchange
$a$ and $v$ and use \eqref{eq:critical} to obtain both equalities.

\step{Two-edge-cuts and short cycles}
If $\{e,f\}$ is a 2-edge-cut with shores $X,Y$, write $x,y$ for the
connected costs on these shores with just the $f$-end protected.
Every spanning tree of $G-e$ uses $f$. Its minimum costs with both
protections or either one are
\[
              C_X+C_Y,\qquad C_X+y,\qquad x+C_Y .
\]
All three are equal. Hence $x+y=L-1$, and using only $f$ to join the
two singly protected trees contradicts the definition of $L$.

We may now use the unmarked, unrooted replacements in the proof of
Lemma~\ref{lem:girth}. Contract a triangle to one vertex. The exterior
neighbors are distinct, and a path through the triangle restores any
choice of one, two or three arms at no extra cost. For a 4-cycle,
contract a $K_{2,3}$ if opposite vertices share an exterior neighbor.
Otherwise use the two adjacent vertices with the opposite ports grouped
together. The earlier proof gives simplicity, bridgelessness and
restoration with no increase. The smaller graph satisfies \eqref{eq:main},
whose right-hand side is nondecreasing in its order. This is impossible.
\end{proof}

\begin{lemma}\label{lem:globalcut}
The graph $G$ has no nontrivial 3-edge-cut.
\end{lemma}
\begin{proof}
Suppose such a cut has shores $F_1,F_2$. Use the notation of
Lemma~\ref{lem:three}, with base costs $b_1,b_2$, and put
$\delta_i=|F_i|-10b_i$. There are no marks and Theorem~\ref{thm:local}
now holds at every order, so the closure argument of Lemma~\ref{lem:shore}
gives $\delta_i\ge1$. Using all three edges with two distinct splits
costs at most $b_1+b_2+2$. Thus \eqref{eq:critical} yields
\[
       0<\delta_1+\delta_2=10(L-1-b_1-b_2)\le10 .
\]
It follows that $\delta_1+\delta_2=10$ and $L=b_1+b_2+2$. All $u_i$
on either shore are positive, since a zero could be combined with a
different split of cost at most one. Hence $v_i,w$ are positive too,
and $\mathcal I$ in Lemma~\ref{lem:shore} consists precisely of the ports that
are leaves before protection in every base-cost tree.

Each cut edge has at least one endpoint in the corresponding set $\mathcal I$.
Otherwise choose base-cost trees making its two endpoints nonleaves,
add all three cut edges and delete this edge. Both endpoints drop from
degree three to two. Opening the remaining cycle adds at most one leaf,
a contradiction. If both sets are nonempty, one has at least two
members, so $\delta_1+\delta_2\ge5+9$. Hence one shore $F$ has empty
$\mathcal I$, the other shore $B$ has all three ports in $\mathcal I$, and
$\delta_F=1$, $\delta_B=9$.

Close $B$ with a new vertex $z$ to obtain $P$. Lemma~\ref{lem:three}
gives $|F|\ge9$, so $|F|=10b_F+1\ge11$. Hence
$|P|=n-|F|+1\le n-10$. If $b_B\ge1$, then $|P|=10b_B+10\ge20$.
By minimality $\ml(P)\le b_B+1$. Replace $z$
in an optimal tree by $F$. If its tree degree is one, use $s_i\le1$
and deduct the former leaf $z$. For degrees two and three use $k_i=0$
or the fully protected connected state. Thus at most $b_F$ leaves
are added, a contradiction.

It remains that $|B|=9$. By Step~3 in the proof of
Proposition~\ref{prop:cyclic} there is a Hamilton path starting at
any prescribed port of $B$. It suffices to find a singly protected
tree of $F$ of cost $b_F$. Close $F$ by a new vertex $z$ with any
joining edge $zp$ as root. The order is $10b_F+2$, so $C=m=b_F$.
Protecting only $p$ makes $z$ a leaf or splits $F$. In a separating
forest $z$ is either isolated and costs one, or $F$ splits. Every split
has positive increment. Thus a witness for $m$ protects just $z$ and
uses exactly one further edge at $z$. Its endpoint in $F$ gives the
desired single protection. Joining to the corresponding path in $B$
gives at most $b_F+1$ leaves, the final contradiction.
\end{proof}

\subsection{The boundary case of order twenty}

\begin{lemma}\label{lem:twenty}
Let $G$ be a simple cubic graph of order twenty and girth at least five.
If $G$ is 3-edge-connected and cyclically 4-edge-connected, it has a
Hamilton path.
\end{lemma}
\begin{proof}
Take a perfect matching, which exists by the matching argument in
Lemma~\ref{lem:match} with no prescribed cycles. Contract the cycles of
its complementary 2-factor, retaining parallel edges between cycles and
discarding chords. Two adjacent attachment points on a cycle allow a
passage through the whole cycle by deleting the edge between them.
An end cycle needs only one attachment. One or two cycles are immediate,
and there are at most four.

With three cycles the underlying simple graph is a triangle or a path.
In a triangle the shortest cycle has length at most six and no chord.
Its two types of target must occur consecutively somewhere. In a path
each end cycle sends at least four edges to the middle and has at least
five vertices. The middle cycle therefore has at least eight vertices,
so each end cycle has length at most $20-8-5=7$ and has no chord. Together they send at least ten edges to the middle, whose length
is at most ten. The lengths are therefore $5,10,5$, with no chord in
the middle cycle. Again there is a transition.

With four cycles all are chordless pentagons. The quotient is 5-regular.
Opposite edges have the same multiplicity, by comparing the degree sums
of complementary pairs of vertices. The three opposite-edge classes
have multiplicities summing to five.
\begin{itemize}
\item If one multiplicity vanishes, the other two are positive by
connectivity and the support is a 4-cycle. Choose an edge in the
smaller class, of multiplicity one or two, as the middle connection.
At each end there is an adjacent position leading to the other neighbor,
and these neighbors are distinct.
\item In the case $3,1,1$, use a connection of multiplicity one.
If either end has two different adjacent targets it can avoid the
choice at the other end. Otherwise both ends can turn only toward
their partners of multiplicity three, which are distinct.
\item In the case $2,2,1$ start again with an edge in the class of
multiplicity one. If either end has two choices proceed as
before. Otherwise the targets around one cycle have cyclic order
$A,C,A,B,B$, with $C$ the target of multiplicity one. Use either edge
to $A$ as the middle connection. This end can turn toward $B$ or $C$,
and the other end has an adjacent position not returning to this
cycle because the multiplicity is only two. We can again choose two
distinct end cycles.
\end{itemize}
In every case the passages concatenate to a Hamilton path.
\end{proof}

\subsection{Transferring the reductions to the unrooted graph}
\begin{proof}[Proof of Theorem~\ref{thm:main}]
By Lemmas~\ref{lem:vertex}, \ref{lem:globalcut} and \ref{lem:twenty}
and \eqref{eq:critical}, $G$ is cyclically 4-edge-connected, has girth
at least five and has order $n=10(L-1)\ge30$. We now work with
$H=G$ and $D=\varnothing$. There is no distinguished edge. In
particular the family under consideration consists of \emph{all}
5- and 6-cycles. The classification for $\EE_e$ alone would leave out
the cycles through $e$. We verify the unrooted reduction hypotheses
directly.

\step{Ten-vertex reductions}
The admissibility tests in Appendix~\ref{app:patch} use only the
degree, girth and cut conditions and the lower bound on the exterior
order. These hold here. All edges are bare, so every extension used in
Proposition~\ref{prop:short} is available, and no reconnection needs
a new root. Computational Lemma~\ref{ck:ten} in its unrooted form
saves ten vertices, including when a fully subdivided $K_4$ is enlarged
by one vertex and a new center is inserted. For the smaller simple
bridgeless cubic graph $G'$, minimality for Theorem~\ref{thm:main}
gives $\ml(G')\le(n-10)/10$, since $10\mid n$ and $n-10\ge20$.
Restore an optimum tree using its exterior partition. Each opening
at a branch vertex costs at most one leaf per unit of cycle rank.
A spanning cycle proves traceability immediately. Otherwise
\[
              \ml(G)\le\ml(G')+1\le n/10=L-1,
\]
a contradiction. Thus none of the excluded fragments occurs.

\step{Intersections and the two remaining reductions}
Start the union construction in Proposition~\ref{prop:short} at
any 5- or 6-cycle. It uses only the exclusion of the preceding
fragments and the local degree and girth tests. The same list of
intersections follows, since there is now no edge to omit.
The path constructions for $T_{233}$ and $T_{234}$ preserve the
selected arms and do not increase the leaf count of an ordinary
tree. For $T_{233}$ the order drops by two and
$\lceil(n-2)/10\rceil=n/10$. For $T_{234}$ the order is unchanged.
If its replacement still had more than $n/10$ leaves in every
spanning tree, it too would be a counterexample of minimum order.
A 2-edge-cut separates one of its inserted diamonds, contrary to
Lemma~\ref{lem:vertex}. Thus neither reduction can apply. This
argument uses no secondary choice among the global counterexamples.

\step{A perfect matching for the full family}
Each intersection class is now a single cycle, $T_{144}$ or $T_{333}$.
Retain the single cycles and make the substitutions of
Lemma~\ref{lem:substitution} for every other class. Their exteriors
are connected by the same six-arm cut argument. The prescribed cycles
in $X$ are disjoint and nonspanning. There are no marks to redirect.
The graph $X$ is 3-edge-connected. Choose any edge of $X$ and
apply \cite[Theorem~1.6]{kmz} if $X$ is not a Klee graph. For a Klee
graph use the coloring argument in Lemma~\ref{lem:match}, which applies
because the prescribed cycles are nonspanning. The chosen edge has no role in defining the cycle
family. The resulting perfect matching covers every replacement
vertex. Lifting it as in Lemma~\ref{lem:substitution} preserves the
selected arms, meets every original short cycle and covers every
vertex of $G$.

\step{Assembly and the contradiction}
Removing this perfect matching leaves a 2-factor. Each cycle of the
factor has length at least seven, since a shorter one would have to
contain a removed edge. Now $J=G$, $s=n$, $x=p=0$ and
$\RR=\varnothing$. The pairing argument has $Q_0=0$, so the reserves
of the ordinary cycles cover all the deficits in \eqref{eq:mid7}.
The construction of Section~\ref{sec:assemble} gives a spanning tree
with $10\ml(G)\le n$. This contradicts $10\ml(G)=n+10$ from
\eqref{eq:critical}.
\end{proof}
\appendix
\section{Small cores and rooted fragments}\label{app:core}

\step{Scope and reproduction of the checks}
The supplementary archive is organized into three stages.
Table~\ref{tab:checks} distinguishes complete input enumerations from
the constructions sought for each input. For every reduction the same
replacement and root must work for both costs. Its restoring forests
may depend on the objective and the exterior state. A successful search
may stop at the first valid construction for that state. If a required
state has no witness, the test fails. Repeated labels are counted
where indicated. Throughout, simplicity is required after deleting
the designated root. In an unrooted test it is required outright.

\begin{table}[htbp]
\centering\small
\caption{Finite checks used in the proof. Numbers in the first
column refer to the computational lemmas. The last column gives the
required outcome, not a count of all possible witnesses.}
\label{tab:checks}
\begin{tabularx}{\linewidth}{@{}llXX@{}}
\toprule
Lemma & Stage & Inputs & Required outcome\\
\midrule
\ref{ck:mark} & Core & Permitted markings, root positions and boundary
states in Section~\ref{sec:short} & A common reduction satisfying
\eqref{eq:lift}.\\
\ref{ck:ten} & Patch & Induced shapes, extensions, root choices and
exterior cuts & An admissible reconnection passing both cost tests.\\
\ref{ck:start} & Core & Small rooted markings and discovery records
through order 18 & Trees or separating forests within the bound.\\
\ref{ck:rootcap} & Core & Rooted interiors and lower bounds on exterior
costs & A replacement preserving the excess over order.\\
\ref{ck:exterior} & Core & $25\,664$ possible three-port vectors for
each orientation & One replacement per input dominating all fourteen
states.\\
\ref{ck:pairs} & Forest & Cycle pairs, chords, subdivisions and
intercycle edges & An exit or the specified lower bounds on exits.\\
\bottomrule
\end{tabularx}
\end{table}

The supplement gives the input data, checksums and instructions for
reproducing each of the six checks. The enumerations use no random
sampling. The three stages of the reference run took 113 seconds
with 32 workers, excluding the separate regeneration of
Table~\ref{tab:eight}. The supplement records the computing environment.
The additional enumerations in Appendix~\ref{app:pair} test the same
mathematical assumptions by a different search. They do not certify
the reductions from arbitrary graphs.

\subsection{Initial cases}

\begin{checklem}\label{ck:start}
The local inequality holds for every choice of bare root and every
marking of the other edges of $K_4$, $K_{3,3}$ and the triangular
prism. It also holds for every unmarked simple 3-edge-connected cubic
core of girth at least five and order at most eighteen.
\end{checklem}
\begin{proof}
The first three cores give $192,2304,2304$ rooted markings, respectively.
Enumerate their spanning trees. Replace marks used by the tree by paths
through their diamonds, and hang each unused diamond from either end.
For a tree avoiding the root test both double and single protection.
For a tree using the root count its ordinary leaves, which gives a
separating forest on deleting the root. These witnesses give the
required upper bounds, irrespective of whether they are optimal.

For the second assertion orient the root as $01$. Process the least
numbered vertex $u$ of deficient degree. Try eligible old neighbors
one at a time in increasing order. After choosing $v$, continue
recursively at $u$ with only old neighbors larger than $v$ eligible.
Reject an edge to an old vertex if the current distance is less than
four. After all such branches, fill the remaining places at $u$ with
consecutively numbered new vertices and continue to the next deficient
vertex. Finish each branch before trying the next choice.
Labeling any target graph in order of discovery from the root exhibits
a branch producing it. Connectivity ensures that not all discovered
vertices can be saturated while undiscovered vertices remain.

Counting repetitions, at orders $10,12,14,16,18$ the numbers of completed
records are $4,76,1828,43\,348,1\,116\,304$. After deleting the root,
every record of order at most sixteen and all but eight of order
eighteen have a Hamilton path starting at a root endpoint. Protecting
that endpoint leaves one leaf, so $C,m\le1$. In each exceptional record there
is a path between the root endpoints such that the remaining vertices
admit a spanning path attachable at one end to the first path. Chords
of the remaining path are allowed. Thus $C\le1$ and $m\le2$, which
suffice at order eighteen. Table~\ref{tab:eight} gives the eight
certificates explicitly.
\end{proof}

\begin{table}[htbp]
\centering\small
\caption{The eight exceptional discovery records of order 18. The
letters \texttt{A} through \texttt{H} represent vertices 10 through
17. Read each of the two path columns as a string of vertices and each
pair in the last column as an edge.}
\label{tab:eight}
\begin{tabular}{@{}rlll@{}}
\toprule
Record & Path $P$ & Path $Q$ & Six further edges\\
\midrule
 703901 & \texttt{0268397FHB41} & \texttt{EGAC5D} & \texttt{4A 8F 9E BD CH DG} \\
 703902 & \texttt{0268397FGA41} & \texttt{EHBD5C} & \texttt{4B 8F 9E AC CH DG} \\
 703903 & \texttt{0268397FHB41} & \texttt{EGAD5C} & \texttt{4A 8F 9E BC CG DH} \\
 703904 & \texttt{0268397FGA41} & \texttt{EHBC5D} & \texttt{4B 8F 9E AD CG DH} \\
 771557 & \texttt{0269387FHB41} & \texttt{EGAC5D} & \texttt{4A 8E 9F BD CH DG} \\
 771558 & \texttt{0269387FGA41} & \texttt{EHBD5C} & \texttt{4B 8E 9F AC CH DG} \\
 771559 & \texttt{0269387FHB41} & \texttt{EGAD5C} & \texttt{4A 8E 9F BC CG DH} \\
 771560 & \texttt{0269387FGA41} & \texttt{EHBC5D} & \texttt{4B 8E 9F AD CG DH} \\
\bottomrule
\end{tabular}
\end{table}

For each row the complete cubic graph consists of the edges of $P$
and $Q$, the five common edges
$\mathtt{01},\mathtt{03},\mathtt{15},\mathtt{27},\mathtt{6E}$ and
the six edges in the last column. The root is $\mathtt{01}$.
The paths partition the vertices. The edge $\mathtt{6E}$ joins an
internal vertex of $P$ to the first vertex of $Q$, giving a spanning
tree avoiding the root. Its only leaves are $0,1$ and the last vertex
of $Q$. Hence $C\le1$, $A,B\le2$ and
$\ps\le6\cdot1+4\cdot2=14\le18$. The record numbers start at one
and count only completions of order eighteen, in the depth-first order
specified above.

\subsection{Comparison with an internal root}

\begin{checklem}\label{ck:rootcap}
For each internally rooted triangle, $K_{2,3}$ or square in
Lemma~\ref{lem:girth}, at least one of the indicated replacements does
not decrease $\ps$ minus the order. It has smaller order or has the same
order and a larger maximum number of disjoint diamonds.
\end{checklem}
\begin{proof}
Let the connected exterior $F$ have $k$ distinct terminals, retaining
any diamonds on the exterior arms. Let $p$ denote the partition of a
nonempty set of selected half-edges by the trees of an exterior forest,
each meeting a selected half-edge. Let $b$ be the minimum connected cost
when all ports are selected and write the remaining minima as $b+v_p$,
with infinity allowed. Joining components and adding half-edges gives
$v_p\ge0$. For a one-part partition $p=(p_1)$ we have $v_p\le k-|p_1|$.

Suppose the rooted interior has $s$ vertices. Enumerate its edge subsets
and root protections, contracting the exterior trees to test connectivity,
component count and acyclicity. For each $p$ let $t_p$ be the least
interior contribution to $C(R)$, and $u_p$ the least contribution to
any of $A(R),B(R),S(R)$. Setting $c=C(R)-b$ gives
\begin{equation}\label{eq:interior-comparison}
\begin{gathered}
 c=\min_p(v_p+t_p),\qquad c+\gamma=\min_p(v_p+u_p),\\
 \ps(R)-|R|=10b-|F|+10c+4\gamma-s .
\end{gathered}
\end{equation}
Enumerate $\gamma\in\{0,1\}$ and
$0\le c\le\min_{p=(p_1)}(k-|p_1|+t_p)$. Initialize lower bounds by
$w_p=\max\{0,c-t_p,c+\gamma-u_p\}$. Iterate the following implications.
\begin{enumerate}
\item In any nontrivial bipartition of the exterior components, some
pair on opposite sides can be joined without increasing the cost.
\item When a missing half-edge is added, some assignment to a part has
no extra cost. Removing it when the part remains nonempty costs at
most one.
\item Two terminals in the same part can be separated by cutting their
tree path at a cost of at most two. If the part has a third terminal,
add the virtual pendant vertices and find where the path from the third
meets the path between the first two. At most one virtual pendant
vertex is adjacent to this branch vertex, since the terminals are
distinct. Cutting a real edge there toward one of the first two ends
separates them at a cost of at most one.
\end{enumerate}
More precisely, if some $q\in I$ is reachable from $p$ for an increment
at most $a$, increase $w_p$ to at least $\min_{q\in I}w_q-a$. Reject
a case when a connected upper bound is exceeded. For a replacement,
substitute $w$ for $v$ in the two minima of
\eqref{eq:interior-comparison}, multiply them by six and four,
respectively, and subtract the replacement order. Compare the largest
such lower bound over admissible replacements with $10c+4\gamma-s$.
The common exterior contribution cancels.

\step{Three ports}
For a rooted triangle with zero, one or two marked nonroot edges, close
by one vertex with any arm as root. The upper bounds on the original
value minus the best test value are $-2,0,0$, respectively. For
$K_{2,3}$ fix an internal root by symmetry. Compare all $32$ markings
of the other five edges with closures by one vertex or a triangle,
allowing an internal or joining edge as root. The maximum difference
is $-2$.

\step{Four ports}
Fix root $01$. When at least one other cycle edge is marked, reflection
leaves five cases. Partition the ports into two pairs and attach each
pair to one of two adjacent vertices. Choose any new edge as root,
allowing a diamond on one nonroot edge. These replacements are simple
and bridgeless. All five maximum differences are nonpositive.

For a bare square omit the diamond in the two-vertex replacement,
since adding it would increase the order. We also allow two paired
connections with a diamond on at most one. Exterior bridges forbid at
most one bipartition of type
$2+2$ since distinct such bipartitions cross. Single-port bridges
arising from arm diamonds are always crossed. Allow possible existing
edges between the exterior ends of $01,02,13$. An edge at any of the
other three pairs gives a square avoiding the root, excluded by the
external-root part of Lemma~\ref{lem:girth} and Computational
Lemma~\ref{ck:exterior} below. A bare connection that could be duplicated
is allowed only as the new root.

The maximum difference is nonpositive with no forbidden pairing and
when $02|13$ or $03|12$ is forbidden. If $01|23$ is forbidden, only
$c=1,\gamma=0$ remains, with upper difference four. Call the two
bridge shores $A,B$ and assign any diamond on the bridge entirely to
one shore. The terminals on each shore are distinct, since otherwise
3-edge-connectivity forces a singleton and two adjacent square vertices
have a common neighbor. Every spanning tree of the exterior uses the
bridge. Cutting it gives a tree on each shore, with the bridge incidence
selected on both. Conversely, any two such trees can be joined by the
bridge. Hence $b=b_A+b_B$, where $b_A,b_B$ are the connected costs with
all three ports selected on each shore.

\step{The bridge separating the two pairs of ports}
We have $C=b+1$ and $\gamma=0$. Relabel the ports of $A$ by $0,1,2$
and those of $B$ by $3,4,5$, with bridge $25$. For $i\in\{0,1,3,4\}$
write $v_i$ for the square vertex incident with arm $i$. Choose the labels so that deleting
the root $v_0v_1$ leaves the path $P=v_0v_4v_3v_1$. Cut the bridge and
form two closures on the same shores, using new vertices $x,y$ in the
second.
\[
\begin{array}{c@{\qquad}l@{\qquad}c}
 &\text{Edges added to the shores}&\text{Root}\\
 M & 04,\ 13,\ 25 & 25\\
 T & 0x,\ 3x,\ 1y,\ 4y,\ xy,\ 25 & xy
\end{array}
\]
Both closures are simple since the ports on each shore are distinct
and $25$ was the only edge between the shores. Each added edge lies
on a cycle. Every bridge within a shore separates its ports into two
nonempty sets, since otherwise it would be a bridge of the original
closure. In either new closure the graph outside that shore is
connected, so the bridge has a detour. Thus both closures are bridgeless.

Call a doubly protected spanning tree of a root-deleted block
\emph{tight} if its cost is $b$. Each shore contributes at least its
base cost, so in a tight tree both shores attain their bases and no
new vertex contributes a leaf. The selected ports record both the
edges used at the boundary of a shore and any root protections there.
We show that tight trees in both replacements would give one in the
original block. In each restoration we keep the shore forests and
their selected ports. A bar in $0431$ denotes an edge of $P$ to omit.
The ends of $P$ are protected.

\step{The matching $M$}
A tight tree uses at least one of $04,13$. If it uses only $04$, restore
$25$ in place of the two root protections to join the two shore trees.
Attach arms $0,4$ and use $0\mid431$. The case of $13$ alone follows
by reflection. If both edges occur, deleting them leaves three
components. One shore is connected and the other has two components
separating the ends of its two square arms. If $B$ is split, restore
$25$ and all four arms and use $0\mid43\mid1$. The middle segment
joins the two components on $B$, and $25$ attaches $A$. The only
remaining case gives a two-component forest on $A$ of cost $b_A$ with
all ports selected and with $0,1$ in different components.

\step{The two new vertices of $T$}
Delete $x,y$ from a tight tree, retaining $25$ if used. Call the
remaining forest $F_0$. Restore the arms corresponding to the edges
used at $x,y$. If both vertices had degree two, $F_0$ has three
components, each meeting at least one arm. Exactly one component
meets two arms. Cut $P$ anywhere between their attachment vertices.
That component joins the two segments, and each other component
attaches by a single arm.

If one vertex had degree two and the other degree one, $F_0$ has two
components. The two arms at the degree-two vertex meet different
components. By reflection the missing arm is $4$ or $0$. When $4$ is
missing, use $043\mid1$ to join arms $0,3$. When $0$ is missing, arms
$1,4$ meet different components. Join $3$ to whichever of $1,4$ meets
the other component, using $04\mid31$ or $043\mid1$, respectively.

If both vertices had degree one, $F_0$ is connected and contains $25$.
For arm sets $\{0,4\},\{1,3\},\{3,4\}$ use $0\mid431$, $043\mid1$,
$04\mid31$, respectively. In each restoration every vertex of $P$ has
degree at least two counting protections. The remaining arm set
$\{0,1\}$ gives a tree on $B$ of cost $b_B$ with only port $5$ selected,
since $25$ is the only edge of $F_0$ between the shores.

\step{Combining the exceptions}
Since $C=b+1$, neither tight tree can be restored directly. Take the
forest on $A$ from $M$ and the tree on $B$ from $T$. Add $25$, arms
$0,1$ and all of $P$. The path joins the two components on $A$, and
$25$ attaches $B$. The selected ports on both shores are unchanged
from their respective trees. The resulting tree has cost $b$, a
contradiction. Hence at least one replacement satisfies $C'\ge b+1$.
Since $m'\ge C'$ and $\gamma=0$, we have
$\ps(R')\ge10(b+1)=\ps(R)$. The order drops by four for $M$ and by
two for $T$, so the chosen replacement strictly increases $\ps$ minus
the order.
\end{proof}

\subsection{An external root and the three-port state space}

\begin{checklem}\label{ck:exterior}
Suppose only edge $01$ of a square is marked and an exterior bridge
separates $01$ from $23$. If the root is not internal to the square,
there is a replacement saving two vertices for which both $C$ and $m$
can be restored at no extra cost.
\end{checklem}
\begin{proof}
Choose the shore with no internal root as the input shore. If the bridge
is the root, retain the root half-edge on the other shore. Assign the
arm diamonds to the corresponding shores. We use only the tree and
forest arguments in the proof of Lemma~\ref{lem:three} to bound the
fourteen costs. They require a connected shore with three distinct
terminals. We do not use the girth assumption or the resulting
nine-vertex lower bound.

Removing half-edges bounds the connected increments. A two-port
separation costs at most two above the base. Indeed a tree with two
protections costs at most one extra, and a cut at a branch vertex of
the terminal path costs at most one more. Without such a branch vertex
the tree is a Hamilton path between the terminals and cutting it costs
two in total. At least two of the three $u_i$ are at most one. When
the port to be separated is itself the branch point, remove its two
tree edges. If the separation is feasible there is a path between
the other two ports avoiding it. Use an edge of that path to reconnect
the two sides. Only three vertices were incident with the two deleted
edges, so the increment is at most three. Cutting two edges toward
different terminals at the branch point also gives $w\le3$.

Normalize the connected cost with all ports selected to zero. The
remaining thirteen coordinates range over
\[
 k_i\in\{0,1\},\quad s_i,v_i\in\{0,1,2\},\quad
 u_i\in\{0,1,2,3,\infty\},\quad w\in\{0,1,2,3\}.
\]
Of the $2^3\cdot3^6\cdot5^3\cdot4=2\,916\,000$ formal vectors, retain
those with at least two $u_i\le1$ and, for $\{i,j,k\}=\{0,1,2\}$,
\[
\begin{aligned}
 \max\{k_j,k_k\}&\le s_i\le1+\min\{k_j,k_k\},\\
 \max\{k_i,\min\{u_j,u_k\}\}&\le v_i\le1+\min\{u_j,u_k\}.
\end{aligned}
\]
This relaxed set has $25\,664$ members. We impose neither the median
bound on $w$ nor the implication $k_i=1\Rightarrow u_i\le1$.

Relabel the arms independently of the square vertices in the statement.
Use $0,1$ for the input shore's square ends, $2$ for its bridge end and
$3,4,5$ on the other shore. The bridge is $25$ and the arms occur in
cyclic order $0,1,3,4$.
The original marked edge lies between the arms $0,1$ in the first
orientation and between $3,4$ in the second. Combine the input shore
and the square into a three-port block.

A replacement $(U,V;e')$ has new vertices $6,7$ joined to the ports
listed in $U,V$, respectively. For two-digit lists add $25$ and $67$.
For three-digit lists no further edges are needed. Insert a diamond
on $e'$. Each edge has a detour, and the skeleton stays connected on
deleting either shore, so internal bridges also have detours.

For each reconnection enumerate the edge subsets, contract the input
components and reject cycles and components missing the output
half-edges. Add the input costs and minimize separately for each
output state. Require a single replacement for which all fourteen
original costs are at most the corresponding replacement costs.
The following lists give the replacements in the order tested. The
last column counts vectors covered for the first time in that orientation.
\[
\begin{array}{c@{\qquad}ccc@{\qquad}r}
\text{Marked side}&U&V&e'&\text{New vectors}\\ \hline
\text{Input}&01&34&06&18\,619\\
 &01&34&16&6073\\
 &03&14&67&568\\
 &025&134&37&286\\
 &034&125&46&118\\ \hline
\text{Opposite}&03&14&67&24\,254\\
 &015&234&27&1410
\end{array}
\]
Each list covers all $25\,664$ vectors. Thus the check requires no
choice among equally good replacements.
\end{proof}

\subsection{Other marked triangles and squares with an external root}
\label{app:other-exterior}

For the remaining marked triangles and squares with external root in
Lemma~\ref{lem:girth}, compare the selected half-edges and their
partitions directly. Enumerate interior forests in which each component
meets a selected port, and minimize the leaf count for each selected set
and partition. Every feasible replacement state must be feasible in the
original fragment within the stated allowance. With at least two marks
on a square, dihedral symmetry leaves adjacent marks, opposite marks,
three marks and four marks.

\section{Reconnections, extensions and exterior cuts}\label{app:patch}

We give the restoration criteria for Computational Lemmas~\ref{ck:mark}
and~\ref{ck:ten}. Admissibility is tested in the core and leaf costs in
the expanded graph. Retained arm diamonds belong to the exterior. Cut
each connection at the junction of its two arms. If the root goes
from an internal vertex $x$ to an external vertex $y$, take the first
edge from $y$ as the new root, which is possible even with a diamond
on the opposite arm.

\subsection{External and crossing roots}\label{app:crossing}

Represent the double protection by two fixed pendant vertices. Do the
same in the parallel block representing $m$. For a crossing root keep
the side at $y$ fixed and regard the pendant vertex or the arm to the
parallel construction at the other end as the exterior end of the old
port at $x$. Cut the new connections and remove any new center. If a
connection was selected, each exterior tree meets a selected port.
Contract each tree, retain the selected attachments and add interior
edges to obtain a connected graph. Let $j=1$ if the removed center
was a leaf and $j=0$ otherwise. It suffices to have
\begin{equation}\label{eq:patchlift}
      \text{number of interior leaves}+\text{cycle rank}\le1+j .
\end{equation}
Expanding the exterior trees preserves cycle rank. The two pendant
vertices ensure that each cycle has a branch vertex, where deleting a
cycle edge creates at most one leaf. If no pairing edge is selected and
there is no new center, the exterior is connected. Attaching a spanning
path of the fragment at one end costs at most one leaf. The fully
subdivided $K_4$ is treated separately below.

Thus each cost increases by at most one and $\ps(R)\le\ps(R')+10$.
In the unrooted version the only additional possibility in the cycle
opening argument is a spanning cycle, which already proves traceability.

When changes to the selected ports are allowed, include every assignment
of unselected ports to exterior trees and charge one extra leaf per lost
half-edge. A singleton component consisting of a fixed pendant vertex
must still be attached. The next subsection gives the precise count for
an internal root.

\subsection{Internal roots}

Write $K=H[U]$. Pair the ports and designate one pair $a,b$ as the
new root. Require a simple bridgeless reconnection in the core. Retain
each boundary diamond on its own arm, taking the bare junction between
the two arms as root. The exterior vertices and edges remain unchanged.
Deleting the new root gives a simple block $R'$ with ten fewer vertices.

Take a tree attaining $C(R')$ and a witness for $m(R')$ in turn. If the
latter is an $S$-forest, first restore the new root to form a tree.
Cut the selected paired edges and contract the exterior trees. Let $X$
be the set of ports counted after cutting. Each ordinary selected pair
contributes both ports and one connection between the corresponding
components. At the new root the rules are as follows.
\begin{itemize}
\item For $C$ count $a,b$ without a connection.
\item For $A,B$ count only $a$ or only $b$, respectively, without a
connection.
\item For $S$ count $a,b$ and their connection.
\end{itemize}
Every exterior component meets $X$, and the connections form a tree on
the components. These conditions may include unrealizable partitions,
which only enlarges the test.

Let $\pi$ partition all ports according to their exterior components.
A revised set $Y$ must still meet every component. Adding before
deleting shows that the exterior leaf increase is at most
$|X\setminus Y|$, even if ports have a common exterior end. An isolated
exterior vertex must retain an attachment. The estimate also accounts
for loss of root protection.

Choose an internal edge set $J$ giving a connected graph together with
$Y$ and the contracted exterior. Its cycle rank is
\begin{equation}\label{eq:patch-rank}
 r=|J|+|Y|+1-10-|\pi|.
\end{equation}
Indeed there are $10+|\pi|$ vertices and $|J|+|Y|$ edges after
contraction. Let $\ell$ count the interior leaves in this
graph and let $z$ of them be ends of the old root. Allow different
$J,Y$ for the two objectives, keeping the pairing and new root fixed.
The bounds tested on the increases are
\[
\begin{aligned}
 C&\quad e\notin J,\qquad r+\ell-z+|X\setminus Y|,\\
 m&\quad r+\ell-\mathbf{1}_{e\notin J}\min\{1,z\}+|X\setminus Y|.
\end{aligned}
\]
In the second line, when $e\notin J$ protect the more favorable endpoint.
If $e\in J$, a final tree still containing it gives $S$ upon its deletion.
Otherwise take either single protection. Open a cycle at a branch vertex
whenever possible. If a spanning cycle remains, open it at the root
when present and protect one end, or open it next to a protected end
otherwise. This costs at most one leaf. Exterior forest edges may also
be deleted during this operation.

For every original choice and full partition minimize the two bounds
separately. If both are at most one, then
\[
 C(R)\le C(R')+1,\qquad m(R)\le m(R')+1,\qquad
 \ps(R)\le\ps(R')+10 .
\]
For other fragment sizes replace $10$ in \eqref{eq:patch-rank} by the order
of the fragment and subtract the actual internal cost of the replacement
from the respective bounds. For a fixed pairing and root, \emph{every}
exterior state must admit \emph{some} restoring edge set. A ten-vertex
marked fragment permits changes of selected ports. The fourteen-vertex
case retains them and distinguishes through, pendant and separated
states of the remaining diamond.

\subsection{The ten-vertex shapes without an internal root}

Let $k$ be the number of ports, here the number of degree-two vertices
of the fragment. By 3-edge-connectivity, parity and the exclusion of a
single cycle, $k\in\{4,6,8\}$. An internal bridge leaves cycles on both
sides since the minimum degree is two. Girth at least five and order ten
force two chordless pentagons joined by a bridge. Denote this graph by
$D_{55}$.

If there is no bridge, delete an edge between degree-three vertices
whenever possible until $k=8$, stopping also if a bridge appears. Each
deletion preserves connectivity and minimum degree two, and increases
$k$ by two. With eight ports there are only two degree-three vertices.
Apart from $D_{55}$ we get three paths with common ends. Their lengths
sum to eleven and the two shortest sum to at least five, giving exactly
\[
 T_{146},\quad T_{155},\quad T_{236},\quad T_{245},\quad T_{335},\quad T_{344}.
\]
With $k=4$ the eighteen incidences at degree-three vertices cannot all
be matched to the eight at degree-two vertices. With $k=6$ and no edge
between degree-three vertices, both incidence counts are twelve, so
each degree-two vertex subdivides a single edge. Suppression gives no
loops or parallel edges by simplicity and the absence of 4-cycles,
and hence gives $K_4$.

Start from the seven eight-port shapes and the fully subdivided $K_4$,
and add back up to two edges between vertices still of degree two.
Require at least four ports and girth at least five. Keeping repeated
isomorphic labelings gives $7,47,57$ records with eight, six and four
ports, respectively, for a total of $111$.

\subsection{The fully subdivided \texorpdfstring{$K_4$}{K4}}\label{app:full-k4}

The original four vertices and the six subdivision vertices are the
parts of a bipartite graph with imbalance two, which precludes a Hamilton
path. If at least one paired edge is selected, all fifteen pairings
satisfy \eqref{eq:patchlift}. With none selected the cost of attaching
the fragment from any single port is at most two.

If an exterior arm carries a diamond, use that arm. With no paired edge
selected the diamond hangs from its exterior end and costs at least one
leaf. Going through the diamond instead saves this leaf and reduces
the extra cost from two to one. This arm cannot itself be the root arm. Suppose it is paired with
a crossing root. In the tree representation of $C(R')$ the fixed
pendant edge forces use of this connection. In $Q(R',\DD)$ the
corresponding edge to the parallel construction may be omitted.
If it and all other paired connections are omitted, the arm diamond
is attached only at its far end and the same saving of one leaf
applies. Otherwise the nonempty case applies.

If all arms are bare, choose an exterior neighbor $x$ not incident with
the root. Two subdivision vertices sharing an exterior neighbor must
correspond to disjoint edges of $K_4$, since otherwise there is a
4-cycle. Thus at least three exterior neighbors are available and at
most two are root endpoints. Adjoin $x$ to the fragment. According as
$x$ meets one or two subdivision vertices, the enlarged fragment has
eleven vertices and seven or five ports. Attach three ports to a new
center and pair the others, saving ten vertices. The two cases admit
$36$ and $10$ acceptable reconnections, respectively. The new center
must use an edge in any tree, excluding the empty case. All edges just
brought inside are bare and avoid the root.

\subsection{Admissibility of exterior connections}\label{app:admissibility}

Work in the core before diamond insertion. Let $F=H-U$, using the
enlarged $U$ in the eleven-vertex cases. Group the port labels by common
exterior end. Each class has size at most three and the corresponding
inside ends have pairwise distance at least three in the fragment.
An exterior end of two ports has degree one in $F$ and defines a
two-label bridge shore. An end of three is an isolated component.
For $p$ distinct exterior ends with $|U|+p<18$, their union with $U$
is a proper shore. If $b$ edges already join exterior ends, require
$3p-k-2b\ge3$. Also impose the degree bound and girth at least five.

Each component of $F$ has at least three labels, and each side of an
internal bridge at least two. As $k\le8$, there are at most two
components. A pair or a three-port star crosses a partition if it uses
labels on both sides. For two components require at least two crossing
groups. For each shore of a bridge require a group joining that shore to
its complement. Then a bridge has a detour directly or via the other
component. New pairing edges and star arms have detours as well, using
a second crossing group when the ends lie in different components.
The possibilities to be checked are the following.
\begin{itemize}
\item For four, six or eight ports use pairs. An odd shore is crossed
automatically. Two-label small shores coincide or are disjoint, and
their two labels cannot be paired. With eight ports there can be one
four-against-four split, requiring at least two crossing pairs. Two
different balanced bridge splits are incompatible. With two components
and a smaller side of three labels, require three crossing pairs. The
three-label component is bridgeless and the other has at most five
labels, so only two-label small bridge shores need be considered there.
If the two components each carry four labels, the same balanced
split test requires at least two crossing pairs. Any bridge within
one component separates its labels two against two. If no new pair
joins the two sides directly, all four labels must be paired into
the other component, since pairing the two labels on either side
is forbidden. That component is connected and supplies a detour
around the bridge. This works even when both components have bridges.
\item With five or seven ports use one three-port star. For five the
exterior is connected and a bridge splits two against three. Forbid
pairing the smaller side. With seven and connected exterior there are,
besides two-label shores, at most two disjoint three-label small shores.
Each must be crossed. With disconnected exterior the split is three
against four, requiring at least two crossing groups. A bridge of the
four-label component splits two against two. All bridge splits are
compatible, and two-label shores do not cross other listed partitions.
\item For $D_{55}$ a balanced split cannot separate the ports of the
two pentagons exactly. Joining one shore to its pentagon would leave
at most two boundary edges. Likewise a three-label component cannot
attach entirely to one pentagon. With six ports two double ends cannot
be adjacent, since they would form a four-label component leaving just
two labels. With four ports a double end cannot be adjacent to another
exterior end. Two adjacent double ends exhaust the exterior with only
two vertices. A double and a single end have only one further edge
into the remaining exterior, which together with its last label gives
a cut of size at most two.
\end{itemize}

Require the new pairs to give distinct nonloop edges on actual ends,
and the three ends of the star to be distinct. Existing edges in $F$
must also be avoided. This can be tested without enumerating $F$.
Take a surviving reconnection. If existing edges block it, at least
one proposed pair is already an edge. Branch over those possibilities,
discard all reconnections blocked by that edge, and repeat until no
reconnection remains or a degree, girth, boundary or split restriction
is violated. An actual exterior blocking every choice would trace a
branch exhausting the reconnections. No such branch occurs. Including
unrealizable partitions only enlarges the search.

There is a further necessary cut condition. For inside ends $v_i$ and
a proper exterior shore with label set $I$, write $\delta_K(Z)$ for the
set of edges of $K$ with exactly one end in $Z$. Put
\[
 d(I)=\min_{Z\subseteq U}
 \left(|\delta_K(Z)|+\left|I\mathbin{\triangle}\{i\mid v_i\in Z\}\right|\right),
 \qquad K=H[U].
\]
If the shore has $b=0$ or $1$ edges to the remaining exterior, adding
a minimizing $Z$ gives a cut of size $d(I)+b$, at least three.
Repeated ports count separately. A balanced four-against-four
split can represent either a bridge or two components. For this
combined test we use the weaker necessary bound $d(I)\ge2$.
In the off-center extension of $T_{145}$ the only additional use
of Proposition~\ref{prop:cyclic} in this test is that each two-label
bridge shore and each three-label component must be a single vertex.
Its labels must form a whole class at a common end. A cut of size three
can isolate a vertex on either side. We therefore impose no uniform
lower bound of four on $d(I)+b$.

\subsection{Internal roots and extensions}

A \emph{record} retains the labels produced by a particular
construction. A \emph{shape} is an isomorphism class of the underlying
fragment, before any root is chosen. Thus the $57$ four-port records
above and the six four-port shapes below count different objects.

\step{Generating shapes}
Start with one vertex. To pass from order $i$ to $i+1$, perform the
following steps for each retained graph.
\begin{enumerate}
\item For each subset of one, two or three vertices of degree below
three, adjoin a new vertex adjacent precisely to that subset.
\item Begin with a single cell containing all vertices. Refine each
cell by the vector of neighbor counts in the current ordered cells.
Order the new subcells lexicographically by these vectors and repeat
until no cell splits.
\item If a nonsingleton cell remains, take the first such cell. In
turn, make each member its first singleton, followed by the remaining
members, and recurse from the refinement step. At a discrete partition
read the sorted edge list in cell order. Keep the least list among
these branches and store only one copy of each resulting list.
\end{enumerate}
An isomorphism preserves the refinement vectors and permutes the
individualization branches. Conversely, identical final lists give an
explicit isomorphism. Thus automorphisms can duplicate search branches
but cannot identify two different shapes. A parent-before-child order
in a spanning tree produces every connected target by the first step.
Passing to representatives loses no extension, since all eligible
neighbor subsets are tried. Minimum degree two and the girth and
port tests are imposed on the completed fragment. This construction
requires no external graph catalogue.

At order ten there are six shapes with four ports and fourteen with six.
For each possible internal root first collect the reconnections
passing both cost tests and then test admissibility for every exterior
pattern.

There are four nine-vertex shapes with five ports. Adjoin the third
neighbor of a degree-two vertex. If it has another neighbor in the
fragment, the enlarged fragment has minimum degree two and at most four
ports, hence exactly four by parity and 3-edge-connectivity. Otherwise
it is a pendant vertex and the fragment has six ports. Every internal
root of the original nine-vertex fragment admits an extension passing
both the cost and cut tests. For a root outside choose an extension
avoiding it. Every such one-pendant extension passes the external-root
test. An additional edge equal to the root falls under the four-port test.

The unique eight-vertex shape with four ports has degree-two vertices
$A,B,C,D$ and edge set
\[
       \{AG,AH,BF,BH,CE,CG,DE,DF,EH,FG\}.
\]
Two ports with a common exterior neighbor would give a nine-vertex
shore with three ports, excluded by cyclic 4-edge-connectivity. Three
cannot share an end either. Extend simultaneously at $A,D$ or at $B,C$.
Adjacent new vertices give the four-port case. When both are pendant,
the two extensions together cover all ten internal root positions.
For a crossing root choose the pair avoiding it. A root joining the two
new vertices again belongs to the four-port case.

For $T_{145}$ use the midpoint of the four-edge path and for $T_{244}$
the midpoint of the two-edge path. Adjoin its third neighbor. If the
third edge is the root, use a neighboring internal vertex on the
four-edge path in the first case, or a long-path internal vertex next
to a branch vertex in the second. These alternative positions are
within distance two of the midpoint. If the new vertex meets the
fragment again, use the ten-vertex minimum-degree-two case with at
most six ports, allowing an internal root. Otherwise use the pendant
extension without an internal root.

\step{External roots}
With the selected ports fixed, the test covers $114$ records. These
are the $111$ labeled records above, the two eleven-vertex extensions
in Appendix~\ref{app:full-k4} and the extension at the midpoint of the
two-edge path of $T_{244}$. For this last extension, $34$ pairings pass
the cost test.

We also test all four pendant extensions with changes to the selected
ports allowed as in Appendix~\ref{app:crossing}. An exterior case
consists of a partition by common exterior ends and an admissible
choice of cuts. We count it once, irrespective of how many branches
are explored to test existing edges. We apply the bounds on $d(I)$
in Appendix~\ref{app:admissibility} and, for the off-center extension
of $T_{145}$, the single-vertex condition there.
\[
\begin{array}{llrr}
\text{Shape}&\text{Position}&\text{Pairings}&\text{Exterior cases}\\ \hline
T_{145}&\text{midpoint}&22&15\,116\\
       &\text{off-center}&14&1753\\
T_{244}&\text{midpoint}&44&19\,760\\
       &\text{off-center}&25&17\,342
\end{array}
\]
The two tests overlap at the midpoint extension of $T_{244}$. Allowing
port changes increases its number of pairings from $34$ to $44$.
In the fixed-port test we checked all $21\,046$ exterior cases even
before applying the bounds on $d(I)$. These bounds leave $19\,760$
cases for either choice of port rule.

\step{Internal roots}
For the internal-root cost tests we used $32$ ten-vertex fragments.
Up to isomorphism these comprise the $20$ shapes of minimum degree two,
$11$ one-pendant extensions of the nine-vertex shapes with five ports
and one two-pendant extension of the eight-vertex shape with four ports.
Count every labeled edge of each representative as a root, including
each added pendant edge, without identifying edges under automorphisms.
This gives $246+132+12=390$ root positions. In total, $12\,023$ choices
of a pairing and a new root pass both cost tests. All $246$ root positions in the first
$20$ shapes pass the exterior tests. For each internal root of an
original eight- or nine-vertex shape considered here, at least one
of the indicated extensions passes those tests.

We also checked the two explicit theta replacements on all $55$ and
$245$ compatible pairs of interior and exterior partitions, respectively.

\section{Exits of cycle pairs and the four-cycle calculation}\label{app:pair}

\begin{checklem}\label{ck:pairs}
Under the pairing rules of Section~\ref{sec:assemble}, every nonspanning
pair of effective total length less than twenty has an exit. The
lower bounds on the number of exits from each side used in Lemma~\ref{lem:terminal}
hold for every admissible pair of the short types specified below.
\end{checklem}

The path searches use only one or two cycles. Generate the cycles at
their original lengths, impose the forbidden-subgraph conditions and
then subdivide. In particular, subdivision vertices are never ports.

\subsection{Pairs of effective total length below twenty}

Write $(t,q,k)$ for the length after subdivision, the number of ports
and the number of subdivision vertices. Then $l=t-k$ is the original
length and $c=(l-q)/2$ the number of chords. The induced matching
condition gives $k\le\lfloor l/3\rfloor$. Girth and the excluded
fragments of types $(8,4)$ and $(9,5)$ imply that a cycle of original
length seven has no chord and one of length eight or nine has at most
one. Indeed, one chord in the latter cases gives two cycles of lengths
five or six covering the original vertices, so marks cannot meet those
vertices and the extension argument applies.

When $t\ge18$, even after the deduction for $A_*$ the effective length
is at least thirteen. Thus we need only $7\le l\le t\le17$ and $q\ge4$.
At most one side of a pair receives the long-cycle deduction, since
a long cycle receiving one component in $A_*$ is fixed to its partner
in $D_*$. Taking the lesser total for the two orientations and requiring
it to be below twenty leaves $575$ parameter pairs, including redundant
ones.

Without identifying symmetric cases, generate all induced matchings
of marks on each cycle and then all possible matching chords. For each
added chord or edge between partners, forbid other adjacencies between
marked endpoints, triangles and 4-cycles. Also forbid cycles of length
at most six through a marked endpoint and of length at most five through
a neighbor of such an endpoint. For the latter tests delete the vertex
under consideration and test the distances between pairs of its
neighbors. Reject only obstructions already present.

For each subdivided cycle with its chords form the compatibility graph
on the ports by searching for spanning paths. If the ports assigned
to the partner do not form a union of whole connected components,
a compatibility edge crosses from a partner port to an exterior port.
The resulting path, followed by the partner edge and the other cycle
opened at that edge, gives an exit. Thus enumerate only nonempty unions
of components with equal numbers of partner ports on the two sides and
at least four exterior ports in all. For the $12\,432$ remaining pairs
of port sets, test every bijection, imposing the forbidden-subgraph
conditions as edges are added. The only cases reaching the full
two-cycle path search are an unsubdivided 7-cycle paired with an
unsubdivided 15-cycle with two chords. Each of the $91\,350$ wirings
has a spanning path starting at an exterior port.

\subsection{Compatibility on short cycles}

With at most one chord and at most one subdivision the compatibility
graph is connected. Without a chord use consecutive vertices around
the cycle. With a chord $0j$, order the ports before subdivision
cyclically as
\[
               1,\ldots,j-1,l-1,l-2,\ldots,j+1 .
\]
For the two transitions between segments use the chord and delete the
two predecessor edges or the two successor edges at the chord ends.
Every other transition deletes just the edge between consecutive ports.
Each cycle edge is cut by exactly one transition, so one subdivision
loses at most one transition. Without a subdivision even deleting one
port preserves connectivity, as required in Section~\ref{sec:ge}.

\subsection{Exit bounds for the four-cycle argument}

The short types of effective length seven are $(7,7,0),(8,7,1)$.
Those of effective length eight are
\[
       (8,8,0),(8,6,0),(9,9,0),(9,7,0),(9,8,1),(9,7,2).
\]
At least one member of each pair has effective length seven, giving
fifteen unordered type pairs. Each underlying shape is unique up to
rotation and reflection. A chord joins vertices at cyclic distance
four. Two marks can occur here only on a 7-cycle, with initial vertices
at distance three. An 8-cycle with a chord cannot be subdivided since
its two pentagons cover every vertex.

Fix these shapes. In increasing order of ports on the first cycle,
choose an available port on the second for each new edge. At each
multiplicity test the pair provided that at least four ports remain
free in total. The counts are by partial wiring, so the same
underlying pair can contribute at several multiplicities.
\begin{center}
\small
\begin{tabular}{@{}lrrrrrr@{}}
\toprule
Partner edges & 1 & 2 & 3 & 4 & 5 & 6\\
Wirings & 743 & 9506 & $47\,464$ & $133\,102$ & $192\,390$ & $92\,106$\\
\bottomrule
\end{tabular}
\end{center}
For each of these $475\,311$ pairs, start a simple path at each available
port of the subdivided pair and extend it through unused vertices until
it spans or all continuations fail. The resulting numbers of exits on
the two sides satisfy the bounds in Lemma~\ref{lem:terminal}.

\subsection{Cross-check of the integer argument}
The following test is redundant in view of Lemma~\ref{lem:terminal}.
For the fourth cycle use the triples
\[
       (6,1,8),\quad(7,1,7),\quad(8,1,8),\quad(9,1,9),\quad(7,0,9)
\]
of port count $Q$, guaranteed connectivity (one for yes) and minimum
actual length. For $1\le k\le5$ and $1\le j\le\lfloor(7+Q-4)/2\rfloor$,
range each entry of the crossing matrix from zero to the smaller of
its row and column capacities. Impose the switch bounds and reject
negative deficits or total deficit one, two or three. At total deficit
zero require that twenty-one plus the fourth length bound be below
thirty. This leaves $11\,389$ matrices.

For each side distribute its minimum required exits between the two
opposite cycles in every possible way, excluding forbidden targets.
At partner multiplicity one require a single target for the pair.
These restrictions leave $10\,103$ assignments in total. In every
assignment the two directions together exceed the capacity of some
entry, even with surplus exits ignored.

\subsection{A second enumeration}
Start with the subdivided cycles. A side with at most one chord and
at most one subdivision has a connected compatibility graph. To avoid
an immediate exit, all its ports must go to its partner. Discard type
pairs for which this is impossible with four exterior ports left in
total. This leaves $73$ parameter pairs.

On each cycle take one representative of each placement of subdivisions
and chords up to rotation and reflection. Subdivision vertices have
cyclic distance at least four from one another, as do the ends of
each chord. For a representative $R$ with compatibility components $B$,
let $a_j(R)$ be the coefficient of $z^j$ in $\prod_B(1+z^{|B|})$.
It counts the possible sets of $j$ partner ports. For representatives
$R,S$ with $q,r$ ports, count $j!\,a_j(R)a_j(S)$ bijections for each
$j\ge1$ with $q+r-2j\ge4$. This gives $1\,028\,550$ wirings before
the forbidden-subgraph tests. Every surviving pair has an exit.

For each of the fifteen short type pairs and each partner multiplicity,
record the ordered pair of exit counts. Keep one copy of each
coordinatewise minimal pair. This gives $98$ profiles, each specifying
the two types, the multiplicity and the two exit counts. Combine two
profiles, allowing repetition, with at most one cycle of effective
length eight. For each crossing matrix impose the capacity, switch
and cut bounds. For every subset of the four cycles the required exits
on that subset must fit on distinct crossing edges incident with it.

Record the four cycle types and the six edge multiplicities. Identify
records under interchange of the two pairs and interchange of the
cycles within either pair, retaining the lexicographically least
record. This leaves $199$ parameter sets. On each cycle label the free
ports by their destination cycle or by the exterior, up to the rotations
and reflections preserving the cycle data. Discard a labeling if a
port to the exterior is compatible with a port to the partner. Count
an arrangement when the following test succeeds separately for each
pair of cycles $a,b$. Seek a bijection between their ports destined
for each other. For each matched pair of ports, form the two sets of
destinations among the other two cycles reachable by a compatible
port on the respective cycles. If both sets are nonempty, their union
must be a singleton. This gives $5\,832\,766$ arrangements. None
admits simultaneous wirings satisfying the forbidden-subgraph tests.
Both searches assume
the same forbidden fragments. The second enumeration serves only as
a cross-check and is not used to prove Lemma~\ref{lem:terminal}.


\begin{thebibliography}{9}
\bibitem{govw}
J.~Goedgebeur, K.~Ozeki, N.~Van Cleemput and G.~Wiener.
\href{https://doi.org/10.1016/j.disc.2019.06.005}{On the minimum leaf number of cubic graphs}.
\emph{Discrete Mathematics} \textbf{342} (2019), 3000--3005.
\href{https://arxiv.org/abs/1806.04451}{arXiv:1806.04451}.

\bibitem{js}
T.~Jordán and Z.~Szigeti.
\href{https://doi.org/10.1137/S0895480199363933}{Detachments preserving local edge-connectivity of graphs}.
\emph{SIAM Journal on Discrete Mathematics} \textbf{17} (2003), 72--87.
\href{https://www.brics.dk/RS/99/35/BRICS-RS-99-35.pdf}{BRICS Report RS-99-35}, 1999.

\bibitem{kmz}
F.~Kardoš, E.~Máčajová and J.~P.~Zerafa.
\href{https://doi.org/10.1007/s00493-024-00126-y}{Three-cuts are a charm: Acyclicity in 3-connected cubic graphs}.
\emph{Combinatorica} \textbf{45} (2025), article 11.
\href{https://arxiv.org/abs/2309.06944}{arXiv:2309.06944}.

\bibitem{west}
D.~B.~West.
\href{https://dwest.web.illinois.edu/pubs/galledm.pdf}{A short proof of the Berge--Tutte Formula and the Gallai--Edmonds Structure Theorem}.
\href{https://doi.org/10.1016/j.ejc.2011.01.009}{\emph{European Journal of Combinatorics} \textbf{32} (2011), 674--676}.

\bibitem{goemans}
M.~X.~Goemans.
\href{https://ocw.mit.edu/courses/18-997-topics-in-combinatorial-optimization-spring-2004/b6ba77a75f4a29063c516b5a56e007d4_co_lec3.pdf}{Lecture 3}.
\emph{18.997 Topics in Combinatorial Optimization}, MIT, Spring 2004. Notes by D.~Stratila.
\end{thebibliography}
\end{document}